\documentclass[12pt,a4paper]{article}%
\usepackage[utf8]{inputenc}
\usepackage{hyperref}
\usepackage{amsmath}
\usepackage{amsfonts}
\usepackage{amssymb}
\usepackage{xcolor}
\usepackage{graphicx}%
\providecommand{\U}[1]{\protect\rule{.1in}{.1in}}
\newtheorem{theorem}{Theorem}

\newtheorem{corollary}[theorem]{Corollary}

\newtheorem{definition}[theorem]{Definition}
\newtheorem{example}[theorem]{Example}

\newtheorem{lemma}[theorem]{Lemma}

\newtheorem{observation}[theorem]{Observation}

\newtheorem{proposition}[theorem]{Proposition}
\newtheorem{remark}[theorem]{Remark}

\newenvironment{proof}[1][Proof]{\noindent\textbf{#1.} }{\ \hfill \rule{0.5em}{0.5em}\bigskip}
\graphicspath{{Slike/}}

\title{Extremal $\sigma$-irregularity under cyclomatic constraints:\\
threshold structure of the extremal graphs}
\author{Darko Dimitrov$^{1}$, Shaohui Wang$^{2}$, Akbar Ali$^{3}$,
Riste \v{S}krekovski$^{1,4}$\\[0.3cm]
{\small $^{1}$ \textit{University of Novo mesto, FI{\v S}, Novo mesto, Slovenia}}\\[0.1cm]
{\small $^{2}$ \textit{Department of Mathematics, Louisiana Christian University,}}\\
{\small \textit{Pineville, LA, USA}}\\[0.1cm]
{\small $^{3}$ \textit{Department of Mathematics, College of Science,}}\\
{\small \textit{University of Ha'il, Ha'il, Saudi Arabia}}\\[0.1cm]
{\small $^{4}$ \textit{University of Ljubljana, FMF, Ljubljana, Slovenia}}\\[0.3cm]
{\small \texttt{darko.dimitrov27@gmail.com},
\texttt{shaohui.wang@lcuniversity.edu},}\\
{\small \texttt{akbarali.maths@gmail.com}, {\small \texttt{skrekovski@gmail.com}}}}
\date{}
\begin{document}

\maketitle

\begin{abstract}
The $\sigma$-irregularity $\sigma(G)=\sum_{uv\in E}(d(u)-d(v))^2$
measures how much the degrees differ across the edges of a graph.
We determine all connected graphs with $n$ vertices and cyclomatic number $c$
that maximize $\sigma$, for every feasible pair $(n,c)$.
Every maximizer is a threshold graph of a special form: a clique
on $n-h$ vertices together with $h$ independent vertices whose
neighbourhoods are equal up to one vertex. If $r=\binom{n-1}2-c$ is the
number of non-adjacent pairs, only $O(\sqrt r)$ such graphs can occur,
and $\sigma$ of each is a linear function of $n$; comparing them
gives all maximizers. For fixed $r\ge4$, the optimal $h$ is
non-increasing in $n$: first the nested star graphs $\mathrm{NS}(n,c)$ are optimal,
then possibly intermediate split graphs, and finally $K_n-E(K_{1,r})$.
In particular $\mathrm{NS}(n,c)$ is the unique maximizer for every $c$ when $n\le14$, but
for every fixed $r\ge4$ it stops being optimal once $n$ is large; the
smallest case is $r=4$, $n\ge16$. Part of the proof of one lemma is computer-assisted: it reduces to
polynomial inequalities, which are verified in exact rational arithmetic. For $c\le n-2$ we also give an independent
proof of the extremal theorem of Ali et al.\ [Discrete Appl.\ Math.\ \textbf{325} (2023) 58--62], and we point
out two gaps in auxiliary arguments used there.
\end{abstract}



\section{Introduction}

Throughout this paper, we consider finite, simple, and undirected graphs.
For a graph $G=(V,E)$, we denote by $d(v)$ the degree of a vertex $v \in V$.
The study of graph irregularity goes back to Collatz and Sinogowitz
\cite{Collatz} and Behzad and Chartrand \cite{Behzad1967}. The Albertson
index is $A(G)=\sum_{uv\in E(G)}\left\vert d(u)-d(v)\right\vert$
\cite{Albertson1997}; see also \cite{Abdo2014c,Abdo2014b,Hansen2005,Lin2021}.
We study its squared variant, the \emph{$\sigma$-irregularity},
\[
\sigma(G)=\sum_{uv\in E(G)}(d(u)-d(v))^2,
\]
introduced by Gutman et al.~\cite{Gutman2018}. Equivalently,
$\sigma(G)=F(G)-2M_2(G)$, where $F(G)=\sum_v d(v)^3$ and
$M_2(G)=\sum_{uv\in E(G)}d(u)d(v)$.
For extremal and inverse problems see
\cite{Reti2019,Dimitrov2023,dkpvs-sict-2026,kpvsd-sict-2024}; for total
$\sigma$-irregularity see
\cite{ds-siiip-2023,Filipovski2025,Knor2025,dfks-msicg-2026}.
Applications include chemical graph theory \cite{Gutman2005,Reti2018} and
network theory \cite{Criado2014,Estrada2010a,Estrada2010b,Snijders1981};
overviews are given in \cite{Ali2021,Abdo2019,Furtula2015}.

For a connected graph with $n$ vertices and $m$ edges, the \emph{cyclomatic
number} is $c=m-n+1$. We maximize $\sigma$ over connected graphs with fixed
$(n,c)$, from trees ($c=0$) to the complete graph ($c=\binom{n-1}2$).
Besides $\sigma$ we use the first Zagreb index $M_1(G)=\sum_{v\in V(G)}d(v)^2$.
For a graph $H$, $p(H)$ denotes the number of unordered pairs of disjoint edges of $H$.

Ali et al.~\cite{Ali2023} characterized the maximizer for $0\le c\le n-2$
(Theorem~4 of \cite{Ali2023}). Two auxiliary results used in their proof have gaps.
\begin{itemize}
\item Lemma~3 of \cite{Ali2023} states that a graph with $m\le n-1$ edges satisfies
$M_1(G)\le m(m+1)$, with equality only for a star together with isolated
vertices. For $m=3$ the triangle is a second equality case:
$M_1(K_3\cup K_1)=M_1(K_{1,3})=12$.

\item Lemma~2 of \cite{Ali2023} states that a maximizer has a vertex of degree $n-1$.
Its proof assumes $d_v=\Delta(G)\le n-2$, moves the $p$ edges $u_iv'$ to
$u_iv$, and computes $\sigma(G')-\sigma(G)$ in their equation~(7).
The next sentence, ``Since $d_v=\Delta(G)$, from (7) it follows that
$\sigma(G')-\sigma(G)>0$'', is not justified: the sum
$\sum_{i=1}^p\bigl[(d_v+p-d_{u_i})^2-(d_{v'}-d_{u_i})^2\bigr]$ in (7) can be
negative under this assumption. For example, in $K_{2,4}$ let $v$ and $u_1$ be
the two vertices of degree $4=\Delta$ and let $v'$ be a common neighbour;
then $p=1$ and this sum equals $1^2-2^2=-3$.
\end{itemize}
Nevertheless, Lemma~2 of \cite{Ali2023} is true; it follows from Theorem \ref{Tm_A}.
Theorem~4 of \cite{Ali2023} is also correct, and we give a different proof in
Section \ref{Sec_Recursive}.

Without any restriction on the number of edges, in \cite{Abdo2018} it was
shown that the maximum of $\sigma$ over all graphs of order
$n$ is attained by the join of a clique of size about $n/4$ and an independent
set of size about $3n/4$. Among maximal $k$-degenerate graphs, $\sigma$ is maximized by the $k$-star $K_k\vee\overline{K_{n-k}}$ \cite{BickleChe2023}; see also \cite{EstesWei2014,Bickle2024}.
The nested star graphs $\mathrm{NS}(n,c)$ studied below coincide with the \emph{fanned
split graphs} of Hansen and M\'elot \cite{Hansen2005}, who proved that they
maximize the Albertson index among all graphs with $n$ vertices and $m$ edges.

\subsection{Main results}

Write $r=\binom n2-m=\binom{n-1}2-c$ for the number of non-adjacent pairs of
vertices. If $m\ge n-1$, every graph that maximizes $\sigma$ among all graphs
with $n$ vertices and $m$ edges is connected and threshold, and so it has a
universal vertex (Theorem \ref{Tm_A}); more generally, every
maximizer of $\sigma+\alpha M_1$, $\alpha\ge0$, is threshold (Theorem
\ref{Tm_B}; it need not be connected). Every maximizer is one of the split
graphs $G_n(h,q_h,i_h)$ of Definition \ref{Def_Cand}, a clique on $n-h$
vertices and $h$ independent vertices with (almost) equal neighbourhoods
(Theorem \ref{Tm_Family}). At most $\sqrt{2r}$ distinct candidates occur, and
$\sigma$ of each is a linear function of $n$; comparing them gives
all maximizers for every feasible $(n,c)$. For fixed $r\ge4$
the optimal $h$ is non-increasing in $n$ (Theorem \ref{Tm_Selection} and
Corollary \ref{Cor_Classes}): first $\mathrm{NS}(n,c)$, then possibly some
intermediate classes, and finally $K_n-E(K_{1,r})$. For $n\le14$,
$\mathrm{NS}(n,c)$ is the unique maximizer for every $c$; the smallest case
where it fails is $r=4$, $n\ge16$. Theorem \ref{Tm_Star} gives a short proof,
independent of the classification, that $K_n-E(K_{1,r})$ is the unique
maximizer for $r\ge7$ and $n\ge3r$.

In the proofs we mostly work with the complement: for a candidate it is a
fixed graph with $r$ edges, and by Lemma \ref{Lemma_Complement}, $\sigma(G)$ is
then a linear function of $n$.

\emph{Computer assistance.} One step of the proof, Case~2 of Lemma~K
(Theorem \ref{Tm_K}) with a large gap, is reduced to three polynomial
inequalities, which are verified by computer (non-negative Bernstein
coefficients, computed in exact rational arithmetic;
 Appendix \ref{App_CertK2}). The other proofs use only finitely many case checks (e.g.\ Table
\ref{Tab_Small}) and polynomial identities that are easily verified. Computer
searches over small graphs were used to find and test conjectures.

\section{Preliminaries}\label{Sec_Prelim}

A vertex $v$ is \emph{universal} if $d(v)=n-1$.
$\sigma_{\max}(n,c)$ is the maximum of $\sigma(G)$ over connected graphs
with parameters $(n,c)$; unless stated otherwise, extremal problems are over
connected graphs, and $0\le c\le\binom{n-1}2$, the upper bound corresponding
to $K_n$. A vertex of degree one is a \emph{leaf}. The star with $n$ vertices
is $K_{1,n-1}$ or $S_n$; $K_k$, $P_k$, $C_k$ are the complete graph, path and
cycle on $k$ vertices; $\cup$ is disjoint union and $kH$ is $k$ disjoint
copies of $H$. The \emph{join} $G\vee H$ is obtained from $G\cup H$ by adding
all edges between $V(G)$ and $V(H)$; so $K_1\vee H$ is $H$ with a universal
vertex added. We write $N(v)$, $N[v]=N(v)\cup\{v\}$ for the open and closed
neighbourhoods, $\overline G$ for the complement (it has $r=\binom n2-m$
edges), and $[P]\in\{0,1\}$ for the indicator of a statement $P$.
$K_n-E(H)$ is $K_n$ with the edges of a copy of $H$ deleted, i.e., the
complement of $H$ padded with isolated vertices to order $n$.

A graph is a \emph{threshold graph} if it can be
obtained from a single vertex by repeatedly adding an isolated or a universal
vertex.

\begin{theorem}[Threshold graph characterization \cite{Mahadev1995}]
\label{Tm_ThresholdChar}For a graph $G$ the following are equivalent:
(1) $G$ is a threshold graph; (2) $G$ contains no induced $2K_2$, $P_4$ or
$C_4$; (3) the neighbourhoods are nested: if $d(u)\ge d(v)$, then
$N(v)\setminus\{u\}\subseteq N(u)$.
\end{theorem}

The complement of a threshold graph is threshold. The vertex added last is
universal or isolated; so a connected threshold graph with at least two
vertices has a universal vertex, and a disconnected one has an isolated vertex.

\begin{lemma}
\label{Lemma_M1p}If $H$ has $r$ edges, then $M_1(H)=r(r+1)-2p(H)$.
\end{lemma}
\begin{proof}
$M_1(H)=\sum_{uv\in E(H)}(d_H(u)+d_H(v))$, and an edge $uv$ is disjoint from
exactly $r+1-d_H(u)-d_H(v)$ edges; summing over all edges counts every disjoint
pair twice.
\end{proof}

\section{Every maximizer is a connected threshold graph}\label{Sec_Threshold}

We prove that the extremal graphs for $\sigma$ are threshold graphs, and
more generally that for every $\alpha\ge0$ the maximizers of $\sigma+\alpha M_1$
are threshold. We prove Theorem \ref{Tm_B} in this section; Theorem \ref{Tm_A} is deduced
from it in Section \ref{Sec_Conn}, once the cell formula of
Section \ref{Sec_Encoding} is available.

\begin{theorem}
\label{Tm_A}Let $n\ge2$ and $n-1\le m\le\binom n2$. Every graph that maximizes
 $\sigma$ among \emph{all} graphs with $n$ vertices and $m$ edges is connected
 and threshold.
Consequently, the maximum of $\sigma$ over connected graphs with $n$ vertices 
and $m$ edges equals the maximum over all such graphs, every connected 
maximizer is a threshold graph, and every vertex of maximum degree of a 
connected maximizer is universal.
\end{theorem}

\begin{theorem}
\label{Tm_B}Let $\alpha\ge0$ be real. Every graph that maximizes 
$f_\alpha=\sigma+\alpha M_1$ among all graphs with $n$ vertices and $m$ edges 
is a threshold graph.
Equivalently, for every real $N\ge n$, every graph $H$ that maximizes 
$N\,M_1(H)-\sigma(H)$ among all graphs with $n$ vertices and $r$ edges is
threshold.
\end{theorem}

For $\alpha>0$ the maximizer need not be connected: for $n=5$, $m=6$ and
$\alpha>10$ it is $K_4\cup K_1$ ($\sigma=0$, $M_1=36$), which beats
$F_{5,2}$ ($\sigma=20$, $M_1=34$; see Section \ref{Sec_Recursive}).

\subsection{Maximizers over all graphs are threshold}

For a graph $G$ write $d_w=d_G(w)$. For distinct vertices $u,v$ put
$X_{uv}=N(u)\setminus N[v]$ and $Y_{uv}=N(v)\setminus N[u]$. Since $N(u)$ is
the disjoint union of $X_{uv}$, $N(u)\cap N(v)$ and, if $uv\in E(G)$,
$\{v\}$, and similarly for $N(v)$, we have
\begin{equation}\label{For_ThrDeg}%
d_u-d_v=\left\vert X_{uv}\right\vert -\left\vert Y_{uv}\right\vert .%
\end{equation}
The pair $\{u,v\}$ is \emph{nested} if $X_{uv}=\emptyset$ or
$Y_{uv}=\emptyset$, and \emph{non-nested} otherwise. Condition (3) of Theorem
\ref{Tm_ThresholdChar} says that $Y_{uv}=\emptyset$ whenever $d_u\ge d_v$, and
by (\ref{For_ThrDeg}) a nested pair with $d_u\ge d_v$ has $Y_{uv}=\emptyset$.
Hence a graph is threshold if and only if all its pairs of distinct vertices
are nested. If $\{u,v\}$ is non-nested, $x\in X_{uv}$ and $y\in Y_{uv}$, then
$x\ne y$, $u\in N(x)\setminus N[y]$ and $v\in N(y)\setminus N[x]$, so
$\{x,y\}$ is non-nested as well. The operation in the next lemma, which moves the edges between $v$ and $Y_{uv}$ to $u$, is the transformation of Kelmans \cite{Kelmans1981}.

\begin{lemma}
\label{Lemma_Shift}Let $\{u,v\}$ be a non-nested pair of $G$, $X=X_{uv}$,
$Y=Y_{uv}$ and $\varepsilon=[uv\in E(G)]$, and let $G^{\prime}$ be obtained
from $G$ by replacing the edge $vy$ by $uy$ for every $y\in Y$. Then
$G^{\prime}$ has the same vertices and the same number of edges as $G$,
$M_1(G^{\prime})-M_1(G)=2\left\vert X\right\vert \left\vert Y\right\vert$ and
\[%
\sigma(G^{\prime})-\sigma(G)=\left\vert X\right\vert \left\vert Y\right\vert
\bigl(3(d_u+d_v)+2\varepsilon\bigr)-2\left\vert Y\right\vert \sum_{x\in
X}d_x-2\left\vert X\right\vert \sum_{y\in Y}d_y .%
\]
\end{lemma}

\begin{proof}
Put $a=\left\vert X\right\vert$ and $b=\left\vert Y\right\vert$. No $y\in Y$
is adjacent to $u$, so $G^{\prime}$ is a simple graph with as many edges as
$G$. Every $y\in Y$ loses the neighbour $v$ and gains $u$; hence only the
degrees of $u$ and $v$ change, they become $d_u+b$ and $d_v-b$, and
$d_u+b-d_v=a$ by (\ref{For_ThrDeg}). Therefore $M_1$ increases by
$(d_u+b)^2-d_u^2+(d_v-b)^2-d_v^2=2b(d_u-d_v+b)=2ab$, and
$F=\sum_wd_w^3$ increases by
\[%
(d_u+b)^3-d_u^3+(d_v-b)^3-d_v^3=3b(d_u+d_v)(d_u-d_v+b)=3ab(d_u+d_v).%
\]
We use $\sigma=F-2M_2$. Only the terms of $M_2$ of edges at $u$ or $v$
change. The term of $ux$, $x\in X$, increases by $bd_x$. For a common
neighbour $t$ of $u$ and $v$ the terms of $ut$ and $vt$ change by $bd_t$ and
$-bd_t$. The term $d_vd_y$ of $vy$, $y\in Y$, is replaced by the term
$(d_u+b)d_y$ of $uy$, an increase by $ad_y$. If $uv\in E(G)$, its term
changes by $(d_u+b)(d_v-b)-d_ud_v=-b(d_u-d_v+b)=-ab$. So $M_2$ increases by
$b\sum_{x\in X}d_x+a\sum_{y\in Y}d_y-\varepsilon ab$, and the formula for
$\sigma$ follows.
\end{proof}

\begin{proof}[Proof of Theorem \ref{Tm_B}]
Let $\alpha\ge0$ and let $G$ maximize $f_\alpha$ among all graphs with $n$
vertices and $m$ edges. Assume that $G$ is not threshold. Among the
non-nested pairs choose $\{u,v\}$ with $d_u+d_v$ maximal, and let
$X,Y,\varepsilon,G^{\prime}$ be as in Lemma \ref{Lemma_Shift}; put
$a=\left\vert X\right\vert \ge1$ and $b=\left\vert Y\right\vert \ge1$. For
$x\in X$ and $y\in Y$ the pair $\{x,y\}$ is non-nested, so
$d_x+d_y\le d_u+d_v$. Summing over the $ab$ pairs $(x,y)\in X\times Y$ gives
$b\sum_{x\in X}d_x+a\sum_{y\in Y}d_y\le ab(d_u+d_v)$, and Lemma
\ref{Lemma_Shift} yields
\[%
f_\alpha(G^{\prime})-f_\alpha(G)\ge ab\bigl(d_u+d_v+2\varepsilon+2\alpha
\bigr)>0.%
\]
Since $G^{\prime}$ has $n$ vertices and $m$ edges, this contradicts the
choice of $G$. Hence $G$ is threshold.

For the second statement let $H$ have $n$ vertices and $r$ edges. The
degrees of $\overline H$ are $n-1-d_H(w)$, so
$\sigma(\overline H)=\sum_{\{w,z\}}(d_H(w)-d_H(z))^2-\sigma(H)
=nM_1(H)-4r^2-\sigma(H)$, the sum being over all pairs of distinct vertices,
and $M_1(\overline H)=M_1(H)-4(n-1)r+n(n-1)^2$. Hence
$f_{N-n}(\overline H)=N\,M_1(H)-\sigma(H)+\kappa$, where $\kappa$ depends only
on $n$, $r$ and $N$. As $H\mapsto\overline H$ is a bijection onto the graphs
with $n$ vertices and $\binom n2-r$ edges, $H$ maximizes $N\,M_1-\sigma$ if
and only if $\overline H$ maximizes $f_{N-n}$; then $\overline H$ is
threshold, and so is $H$.
\end{proof}

\section{Sparse graphs and nested star graphs}\label{Sec_Recursive}\label{Sec_RecurConstruct}

Using Theorem \ref{Tm_A}, we give a short proof of the sparse
characterization of Ali et al.~\cite[Theorem~4]{Ali2023}, which avoids
Lemmas~2 and~3 of~\cite{Ali2023}. For $n\ge3$ and $0\le c\le n-2$ let
$F_{n,c}=K_1\vee\bigl(S_{c+1}\cup(n-c-2)K_1\bigr)$, i.e., the star $S_n$ with
leaves $v_1,\dots,v_{n-1}$ plus the $c$ edges $v_1v_2,\ldots,v_1v_{c+1}$;
$F_{n,0}=S_n$.

\begin{theorem}[Ali et al.~\cite{Ali2023}, Theorem~4]
\label{Tm_Ali}For $n\ge 4$ and $0\le c\le n-2$, the graph $F_{n,c}$ is the 
unique connected graph maximizing $\sigma(G)$ among all connected graphs with 
$n$ vertices and cyclomatic number $c$. Moreover,
\[%
\sigma(F_{n,c}) = (n-1)(n-2)^2 - 2c(2n-5) + c^2(c-1).%
\]

\end{theorem}

\begin{proof}
By Theorem \ref{Tm_A}, every connected maximizer $G$ has a universal vertex
$u$. The graph $H=G-u$ has $n-1$ vertices and $c$ edges, and
$d_G(v)=d_H(v)+1$ for $v\ne u$. Since $\sum_vd_H(v)=2c$ and
$\sum_vd_H(v)^2=M_1(H)$,
\[%
\sigma(G)=\sum_{v\ne u}\bigl(n-2-d_H(v)\bigr)^2+\sigma(H)
=(n-1)(n-2)^2-4c(n-2)+M_1(H)+\sigma(H).%
\]
Lemma \ref{Lemma_M1p} gives $M_1(H)\le c(c+1)$. If $c\ge1$, every edge of $H$
has endpoint degrees between $1$ and $c$, so $\sigma(H)\le c(c-1)^2$. Both
bounds are attained by $K_{1,c}\cup(n-c-2)K_1$. For $c\ge2$, equality in the
second bound forces every edge to join a vertex of degree $c$ to a leaf, so
$H$ is this graph (the triangle, which attains the first bound for $c=3$, is
excluded); for $c\le1$ it is the only graph with $c$ edges up to isolated
vertices. Substitution gives the formula and the uniqueness.
\end{proof}

For $r\ge1$ write $r=\binom t2+s$ with $t\ge2$ and $0\le s<t$, and let the
\emph{quasi-complete graph} $QC(r)$ be $K_t$ together with, if $s>0$, a vertex adjacent
to $s$ of its vertices; $QC(0)$ has no edges. For $n\ge3$ and
$0\le c\le\binom{n-1}2$ the \emph{nested star graph} is
$\mathrm{NS}(n,c)=K_n-E(QC(r))$ with $r=\binom{n-1}2-c$. It is a connected
threshold graph, as $QC(r)$ is threshold and has $t+[s>0]\le n-1$ vertices
(because $r\le\binom{n-1}2$).
Since $K_1\vee(K_{n-1}-E(X))=K_n-E(X)$ and $c-(n-2)$ corresponds to the same
$r$ at order $n-1$, we get $\mathrm{NS}(n,c)=K_1\vee\mathrm{NS}(n-1,c-(n-2))$
for $c>n-2$, while $\mathrm{NS}(n,c)=F_{n,c}$ for $c\le n-2$ (for $r\ge1$,
$t=n-2$ and $s=n-2-c$, or $t=n-1$ and $s=0$ if $c=0$; for $r=0$ both graphs
are $K_3$). This is the recursive description of
the fanned split graphs of~\cite{Hansen2005}.
\section{The extremal graphs}\label{Sec_Conj}

By Theorem \ref{Tm_A} it suffices to consider connected threshold
graphs. In this section we state the main results; the proofs are given in
Sections \ref{Sec_Encoding}--\ref{App_Selection}.

Fix $n\ge3$ and a feasible cyclomatic number $0\le c\le\binom{n-1}2$, and let
\[
r=\binom{n-1}2-c=\binom n2-m
\]
be the number of non-adjacent pairs of vertices. For $r=0$ the only graph is
$K_n$. For $r\ge1$ write $r=\binom t2+s$, where $t\ge2$ and $0\le s<t$ are
unique, and for $1\le h\le t$ put
\[
q_h=\left\lfloor\frac{r-\binom h2}{h}\right\rfloor,\qquad
i_h=r-\binom h2-hq_h\in[0,h-1],\qquad v_h=h+q_h+[i_h>0].
\]
The least order at which a connected graph with $r$ non-edges exists is
$n_{\min}(r)=t+1+[s>0]$, the least $n\ge3$ with $r\le\binom{n-1}2$.

\begin{definition}[the candidates]\label{Def_Cand}
Let $h\ge1$, $q\ge0$ and $0\le i<h$, and let $n\ge h+q+[i>0]+1$. The graph
$G_n(h,q,i)$ has vertex set $K\cup X$, where $|K|=n-h$ and
$X=\{x_1,\dots,x_h\}$, such that $K$ is a clique, $X$ is an independent set,
and for a fixed set $Q\subseteq K$ with $|Q|=q$ the following holds. If
$i=0$, every $x_j$ is adjacent to all vertices of $K\setminus Q$. If $i>0$,
for a fixed vertex $w\in K\setminus Q$, every $x_j$ is adjacent to all
vertices of $K\setminus(Q\cup\{w\})$, and $x_1,\dots,x_{h-i}$ are moreover
adjacent to $w$.
\end{definition}

Thus $G_n(h,q,i)$ is a split graph whose $h$ independent vertices have equal
neighbourhoods up to the vertex $w$. Its non-adjacent pairs are the
$\binom h2$ pairs inside $X$, the $hq$ pairs between $X$ and $Q$, and the $i$
pairs $x_jw$ with $j>h-i$; so it has $r=\binom h2+hq+i$ non-edges, and
$q=q_h$, $i=i_h$ are determined by $r$ and $h$ through division with
remainder. The $n-h-q-[i>0]\ge1$ vertices of $K\setminus Q$ (if $i=0$),
respectively $K\setminus(Q\cup\{w\})$ (if $i>0$), are universal; so $G_n(h,q,i)$ is a connected threshold graph; this is why we require
$n\ge v_h+1$. For $i=0$,
\[
G_n(h,q,0)=K_{n-h-q}\vee\bigl(K_q\cup\overline{K_h}\bigr).
\]
The number $h$ of independent vertices is the \emph{class} of the graph.
Two cases are special. For $h=1$ we get $G_n(1,r,0)=K_{n-1-r}\vee(K_r\cup K_1)
=K_n-E(K_{1,r})$, the \emph{star class}. For $h=t-1$ and $h=t$ we get the
same graph, which is the nested star graph $\mathrm{NS}(n,c)$ of
Section \ref{Sec_Recursive} (see Section \ref{Sec_Members}); this is the
\emph{nested star class}. In statements about optimal classes we use the
index $t-1$ for $\mathrm{NS}(n,c)$; the duplicate index $t$ is not listed
separately.

For $1\le h\le t$ put
\begin{align*}%
M_h&=i_h(q_h+h)^2+(h-i_h)(q_h+h-1)^2+q_h\,h^2+i_h^2,\\%
\sigma_h&=i_h(h-i_h)+i_hq_h^3+(h-i_h)q_h(q_h-1)^2%
       +i_h(q_h+h-i_h)^2,\\%
W_h(n)&=nM_h-4r^2-\sigma_h,
\end{align*}
and write $M_{\mathrm{NS}}=M_{t-1}$, $\sigma_{\mathrm{NS}}=\sigma_{t-1}$ and
$v_{\mathrm{NS}}=v_{t-1}=n_{\min}(r)-1$. Let
$\mathcal I_{n,r}=\{1\le h\le t:v_h\le n-1\}$ be the set of feasible classes.
At each order $n$, $\mathcal F_r$ denotes the feasible graphs
$G_n(h,q_h,i_h)$, $h\in\mathcal I_{n,r}$, with isomorphic repetitions
identified.

\begin{theorem}[the maximizers]\label{Tm_Family}
Let $n\ge3$, $0\le c\le\binom{n-1}2$ and $r=\binom{n-1}2-c\ge1$. Then
$\sigma(G_n(h,q_h,i_h))=W_h(n)$ for every $h\in\mathcal I_{n,r}$, and every
connected graph with $n$ vertices and cyclomatic number $c$ that maximizes
$\sigma$ is isomorphic to one of these graphs. Consequently
\[
\sigma_{\max}(n,c)=\max_{h\in\mathcal I_{n,r}}W_h(n),
\]
and the maximizers are exactly the graphs $G_n(h,q_h,i_h)$ for the indices $h$
attaining this maximum, with isomorphic duplicates removed. There are at most
$t-1<\sqrt{2r}$ distinct candidates, so all maximizers, including ties, are
found with $O(\sqrt r)$ arithmetic operations.
\end{theorem}

\begin{proof}
The formula for $\sigma$ is Lemma \ref{Lemma_Values}. Let $G$ be a maximizer.
By Theorem \ref{Tm_A} it is a connected threshold graph, so its complement,
without isolated vertices, is encoded by a strict partition $a$ of $r$ with
$a_1\le n-2$, and $G$ maximizes $\Psi_n(a)=\sum_j\psi_j(a_j)$ by Lemma \ref{Lemma_Sep}
(Section \ref{Sec_Encoding}). By Theorem \ref{Tm_Induction}, $a$ is a family
partition; a family partition of $r$ with $h$ parts is the diagram $D_h$ of
$H_h$ (Section \ref{Sec_Members}), so $G\cong G_n(h,q_h,i_h)$. The classes
$t-1$ and $t$ give the same graph, and $t-1\in\mathcal I_{n,r}$ because
$v_{t-1}=n_{\min}(r)-1\le n-1$.
\end{proof}

For $r=1,2,3$ the maximizers are $K_n$ minus an edge, minus a path $P_3$, and
minus a triangle, respectively, by Theorem \ref{Tm_Family}. For $n\le3$ the
problem is trivial: the connected graphs are $K_1$, $K_2$, $P_3$ and $K_3$.

\begin{figure}[ht]
\centering
\includegraphics[width=\textwidth]{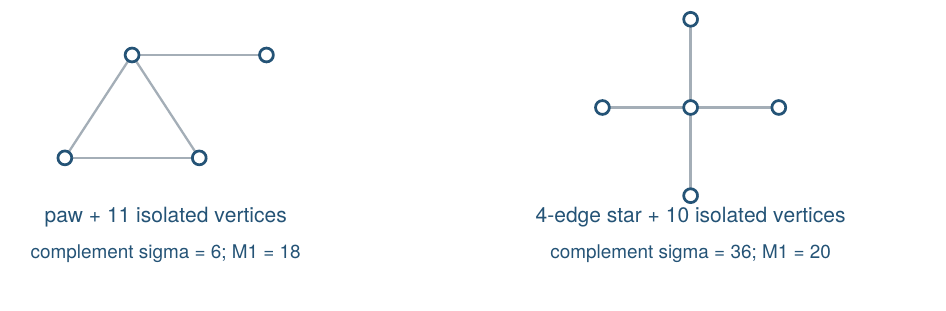}
\caption{The two maximizers for $n=15$, $r=4$ and $c=87$,
shown through their complements (including the isolated vertices).
Both resulting connected graphs have $\sigma=200$.
The complement on the left corresponds to $\mathrm{NS}(15,87)$; the right is $K_n-E(K_{1,r})$.}
\label{Fig_Tie}
\end{figure}

\begin{example}\label{Ex_r4}
Let $r=4$, i.e., $c=\binom{n-1}2-4$, $n\ge5$. Then $t=3$, and the classes are
$h=1$ ($q=4$, $i=0$: $M_1=20$, $\sigma_1=36$) and $h=2$ ($q=1$, $i=1$:
$M_2=18$, $\sigma_2=6$), the latter being $\mathrm{NS}(n,c)$. Hence
\[
\sigma\bigl(K_n-E(K_{1,4})\bigr)=20n-100,\qquad\sigma\bigl(\mathrm{NS}(n,c)\bigr)=18n-70 .
\]
The star class is feasible for $n\ge6$. So $\mathrm{NS}(n,c)$ is the unique maximizer
for $5\le n\le14$, both are maximizers
for $n=15$ (with $\sigma=200$), and $K_n-E(K_{1,4})$ is the unique maximizer
for $n\ge16$ (Figure \ref{Fig_Tie}). In particular $\mathrm{NS}(n,c)$ is not extremal in general.
\end{example}

\begin{remark}
\label{Obs_Why}The complement explains this behaviour. By Lemma
\ref{Lemma_Complement}, $\sigma(K_n-E(H))=n\,M_1(H)-4r^2-\sigma(H)$ is affine
in $n$ with slope $M_1(H)=r(r+1)-2p(H)$ (Lemma \ref{Lemma_M1p}). For large $n$
the complement with the fewest pairs of disjoint edges wins, which for $r\ge4$
is the star ($p=0$); for small $n$ the term $\sigma(H)$ matters, and the
complement $QC(r)$ of $\mathrm{NS}(n,c)$ has small $\sigma$. In Example
\ref{Ex_r4}, $(M_1,\sigma)$ is $(18,6)$ for $QC(4)$ and $(20,36)$ for
$K_{1,4}$, which gives the tie at $n=15$.
\end{remark}

For fixed $r$, each $W_h$ is affine in $n$, and the next theorem describes
which class wins as $n$ grows. Put $C^+=\{1\le h\le t-2:M_h>M_{\mathrm{NS}}\}$.
For $2\le h\le t-1$ put $y_h=(\sigma_1-\sigma_h)/(M_1-M_h)$ (here
$M_1>M_h$ by Lemma \ref{Lemma_Shape}) and $n^{\ast}(r)=\max_{2\le h\le t-1}y_h$;
this is the real crossover at which the star class $K_n-E(K_{1,r})$ reaches
the best other candidate. Further, $n_{\mathrm{NS}}(r)$ is the
largest order at which $\mathrm{NS}$ is optimal; if a crossover is an integer, both
candidates are maximizers there. Put $z_h=(\sigma_h-\sigma_{h+1})/(M_h-M_{h+1})$
when $M_h\ne M_{h+1}$. The notation $O_h(1)$
means a quantity bounded as $r$ grows with $h$ fixed.

\begin{theorem}[selection rule]
\label{Tm_Selection}Let $r\ge4$.
\begin{enumerate}

\item[(a)] \emph{(star class)} $K_n-E(K_{1,r})$ is a maximizer if and only
if $n\ge n^{\ast}(r)$, and it is the unique one if and only if
$n>n^{\ast}(r)$. For $r\ge29$,
\[%
n^{\ast}(r)=\tfrac32r+\tfrac{11}2+\tfrac{12}{r-3}\ (r\text{ odd}),\qquad %
n^{\ast}(r)=\tfrac32r+\tfrac{11}2+\tfrac7{r-2}\ (r\text{ even}),%
\]
so $K_n-E(K_{1,r})$ is the unique maximizer exactly for
$n\ge\lceil3(r+4)/2\rceil$. For $4\le r\le28$, the exact crossover is given in
Table \ref{Tab_Small}; it is the $\mathrm{NS}$ crossover except at $r=25$.

\item[(b)] \emph{(nested star class)} $\mathrm{NS}(n,c)$ is a maximizer if and only
if $n_{\min}(r)\le n\le n_{\mathrm{NS}}(r)$, where
\[%
n_{\mathrm{NS}}(r)=\min_{h\in %
C^+}\max\{v_h,\left\lfloor(\sigma_h-\sigma_{\mathrm{NS}})/(M_h-M_{\mathrm{NS}})\right\rfloor\}
\]
and $C^+\subseteq\{h<t/2\}$. For example $n_{\mathrm{NS}}=47,83,272,8695$ for
$r=29,100,1000,10^6$.

\item[(c)] \emph{(order of the winners)} The optimal class $h$ is
non-increasing in $n$ and each class is optimal on an interval: first $\mathrm{NS}$,
then a subsequence of $h_1,\dots,2$ in decreasing order ($h_1=\max C^+$;
in general not all of these classes occur), and finally the star class $h=1$.
If $h+1$ and $h$ are consecutive winners, the switch occurs at the least
integer $n\ge\max(z_h,v_h+1)$, and $z_h=\tfrac{(2h+1)r}{h(h+1)}+O_h(1)$.
\end{enumerate}
\end{theorem}

\begin{proof}By Theorem \ref{Tm_Family} it suffices to compare the members of
$\mathcal F_r$. This is done in Section \ref{App_Selection}: part (a) is
Theorem \ref{Tm_Starfam} together with Corollary \ref{Cor_Argmax}, part (b) is
Theorem \ref{Tm_RangeNS}, and part (c) is Theorem \ref{Tm_Order}.\end{proof}

\subsection{Classes of maximizers}\label{Sec_Classes}

By Theorem \ref{Tm_Family}, every maximizer is a split graph
$G_n(h,q_h,i_h)$: a clique of order $n-h$ together with $h$ independent
vertices with (almost) equal neighbourhoods, and its class is $h$.
Theorem \ref{Tm_Selection} shows that, for fixed $r$, $h$ is non-increasing
in $n$. Translated to $(n,c)$, this gives four classes.

\begin{corollary}[classes of maximizers]
\label{Cor_Classes}Let $n\ge3$, $0\le c\le\binom{n-1}2$ and
$r=\binom{n-1}2-c$.
\begin{enumerate}
\item[(i)] \emph{Trivial class} ($r\le3$). The maximizer is $K_n$ for
$r=0$, and $K_n$ minus an edge, a path $P_3$ or a triangle for $r=1,2,3$. Here $\mathrm{NS}(n,c)$ is the maximizer.

\item[(ii)] \emph{Star class} ($h=1$). For $r\ge4$, the graph
$K_n-E(K_{1,r})=K_{n-1-r}\vee(K_r\cup K_1)$ is the unique maximizer if and
only if $n>n^\ast(r)$ (Theorem \ref{Tm_Selection}(a)). For $n\ge49$ this
happens exactly when
\[
\binom{n-1}2-\Bigl\lfloor\frac{2n-12}3\Bigr\rfloor\le c\le\binom{n-1}2-4.
\]

\item[(iii)] \emph{Intermediate classes} ($2\le h\le h_1$, where
$h_1=\max C^+$; only some of them occur for a given $r$). Each occurring
class $h$ is optimal on an interval of orders $n$ between the $\mathrm{NS}$ range and
the star range. For fixed $h\ge2$ and $\varepsilon>0$ there is $r_0$ such that
for $r\ge r_0$ the class $h$ is the unique maximizer whenever
\[
\frac{h(h-1)}{2h-1}+\varepsilon\le\frac rn\le\frac{h(h+1)}{2h+1}-\varepsilon,
\]
and is not a maximizer if $r/n$ lies outside
$\bigl[\frac{h(h-1)}{2h-1}-\varepsilon,\frac{h(h+1)}{2h+1}+\varepsilon\bigr]$.

\item[(iv)] \emph{Nested star class} ($h=t-1$). $\mathrm{NS}(n,c)$ is a maximizer if
and only if $n\le n_{\mathrm{NS}}(r)$ (Theorem \ref{Tm_Selection}(b)). This class
contains all pairs with $c\le n-2$ (Theorem \ref{Tm_Ali}) and all pairs with
$n\le14$; for $n\le14$ the maximizer is unique.
\end{enumerate}
If two classes $h\ne k$ are both optimal at $n$, then $M_h\ne M_k$ and $n=(\sigma_h-\sigma_k)/(M_h-M_k)$; so ties occur only at integral crossover points.
\end{corollary}

\begin{proof}
Parts (i), (ii) first statement and (iv) are Theorem
\ref{Tm_Family} and Theorem \ref{Tm_Selection}(a),(b), read
through Definition \ref{Def_Cand}. For the explicit range in (ii): for $r\ge29$,
Theorem \ref{Tm_Starfam} (with Theorem \ref{Tm_Family}) says that
$K_n-E(K_{1,r})$ is the unique maximizer exactly for
$n\ge\lceil3(r+4)/2\rceil$, that is, $r\le\lfloor(2n-12)/3\rfloor$. For
$4\le r\le28$, Table \ref{Tab_Small} gives $n^{\ast}(r)\le\frac{243}5<49$, so
for $n\ge49$ the star class is the unique maximizer, and indeed
$r\le28\le\lfloor(2n-12)/3\rfloor$.

For (iii), fix $h$ and put $n=\lambda r$. By (\ref{For_Rho}),
$W_k(n)/r^3\to g(k):=\lambda/k-1/k^2$ for each fixed $k$, locally uniformly
in $\lambda$, while $W_k(n)/r^3\le\lambda/k+O(r^{-1/2})$ uniformly in $k\le t$
(as $M_k\le r^2/k+O(kr+k^3)$, $k\le\sqrt{2r}$ and $\sigma_k\ge0$). Since $g$ is
unimodal, $h$ is its unique integer maximizer iff
$\frac{2h+1}{h(h+1)}<\lambda<\frac{2h-1}{h(h-1)}$. Hence, with margin
$\varepsilon$, class $h$ (feasible, as $v_h=r/h+O(h)<n$) beats every class
$k\le K_0(h,\varepsilon)$ by the limits and every $k>K_0$ by the uniform
bound, while outside the enlarged range class $h+1$ or $h-1$ beats it (for
large $\lambda$ use that $W_{h-1}-W_h$ increases in $n$, and for small $\lambda$ that $W_{h+1}-W_h$ decreases in $n$, as $M_{h-1}>M_h>M_{h+1}$ for large $r$ by
Lemma \ref{Lemma_Mdec}; $h+1$ is feasible whenever $h$ is). The statements on
$c\le n-2$ and $n\le14$ follow from Theorem \ref{Tm_Ali} and from Theorem
\ref{Tm_Family} evaluated for $n\le14$. Finally, by Theorem \ref{Tm_Order} only classes in $\{1,\dots,h_1\}\cup\{t-1\}$ can be optimal, and their values $M$ are pairwise distinct, so $W_h(n)=W_k(n)$ forces $n=(\sigma_h-\sigma_k)/(M_h-M_k)$.
\end{proof}

\begin{figure}[ht]
\centering
\includegraphics[width=\textwidth]{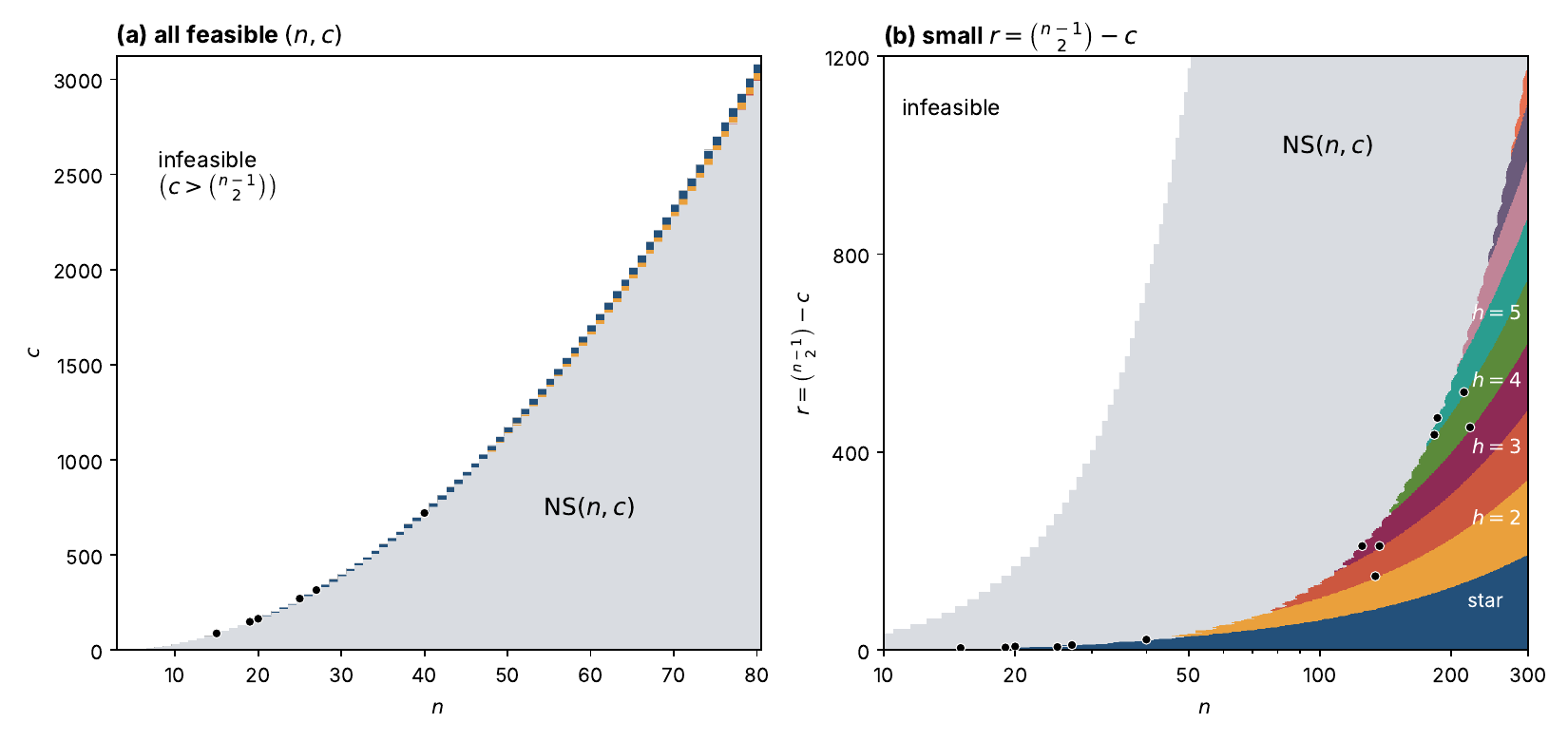}
\caption{Classes of maximizers. (a) All feasible $(n,c)$ with $n\le80$; the
non-$\mathrm{NS}$ classes form the thin coloured strip near $c=\binom{n-1}2$. (b) The
same data for $n\le300$ and $r=\binom{n-1}2-c\le1200$: star class (dark
blue), intermediate classes $h=2,3,\dots$ (coloured bands, from bottom to
top), $\mathrm{NS}$ class (light grey); the white region is infeasible. The black dots
mark the ties, i.e., the pairs $(n,c)$ with two maximizers. Computed from Theorem \ref{Tm_Family}.}
\label{Fig_Phase}
\end{figure}

\begin{figure}[ht]
\centering
\includegraphics[width=\textwidth]{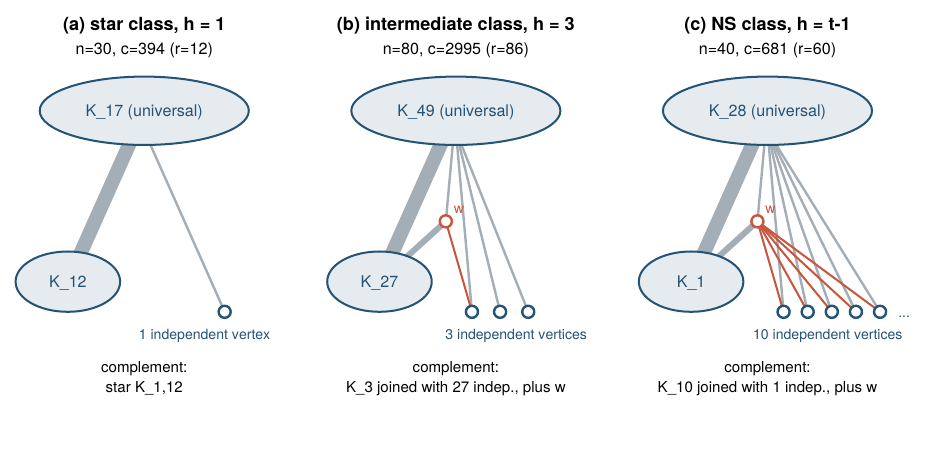}
\caption{One maximizer from each non-trivial class, drawn as in
Definition \ref{Def_Cand}: a universal clique, a clique $K_q$, the
vertex $w$ (orange) and $h$ independent vertices; thick grey bands are
complete joins. (a) $n=30$, $r=12$: star class. (b) $n=80$, $r=86$:
class $h=3$, $q=27$, $i=2$. (c) $n=40$, $r=60$: $\mathrm{NS}$ class with $h=10$,
$q=1$, $i=5$ (five of the ten independent vertices are drawn).}
\label{Fig_Classes}
\end{figure}

Since $2r/n$ is the average number of non-neighbours of a vertex,
part (iii) says that the number $h$ of independent vertices is close to this
average: up to $o(1)$, the bounds in (iii) are
$h-\frac12-\frac1{2(2h-1)}\le 2r/n\le h+\frac12-\frac1{2(2h+1)}$
(for small $r$ the error matters: in Figure \ref{Fig_Classes}(b), $h=3$
and $2r/n=2.15<2.4$).
For example, for $n=300$ the classes along increasing $r$ are: star for
$4\le r\le196$, then $h=2,3,\dots,9$ on consecutive intervals
($197\le r\le348$, $349\le r\le490$, \dots, $1117\le r\le1212$), and $\mathrm{NS}$ for
$r\ge1213$. Figure \ref{Fig_Phase} shows the classes for $n\le300$ and $r\le1200$, and
Figure \ref{Fig_Classes} shows one maximizer from each non-trivial class.

 We note two features of Figure \ref{Fig_Phase}. First, the
non-$\mathrm{NS}$ classes occupy only a thin strip near the complete graph. For
$20\le n\le300$ every maximizer with $r>n^2/57$ is $\mathrm{NS}(n,c)$, and since
numerically $n_{\mathrm{NS}}(r)\approx8.70\sqrt r$, the width of the strip is about
$n^2/76$ for large $n$ (these constants are empirical).
Second, for fixed $r$ the class
changes monotonically with $n$ (Theorem \ref{Tm_Selection}(c)), but for
fixed $n$ it need not be monotone in $c$ near the class boundaries; for
example, for $n=20$ the maximizer is $K_n-E(K_{1,r})$ for $r=4,5$, $\mathrm{NS}$
for $r=6$, and both for $r=7$.

For fixed $r$ the intervals of the classes follow from
Theorem \ref{Tm_Family}: class $h$ is feasible from $n=v_h+1$ on, and two
classes with $M_h\ne M_k$ can change order only at
$n=(\sigma_h-\sigma_k)/(M_h-M_k)$. Comparing the values $W_h(n)$ at and
between these points gives Table \ref{Tab_Transitions}.

\begin{table}[ht]
\centering
\small
\caption{Maximizers for selected values of $r$, as $n$ increases;
$\mathrm{St}=K_n-E(K_{1,r})$ and $G(h,q,i)=G_n(h,q,i)$.
All orders begin at $n_{\min}(r)$. The maximizer is unique except where two graphs are listed.}
\label{Tab_Transitions}
\begin{tabular}{rlll}
\hline
$r$ & Unique $\mathrm{NS}$ & Intermediate phases or ties & Unique $\mathrm{St}$\\
\hline
4 & $5\le n\le14$ & $n=15$: $\mathrm{NS},\mathrm{St}$ & $n\ge16$\\
5 & $5\le n\le18$ & $n=19$: $\mathrm{NS},\mathrm{St}$ & $n\ge20$\\
6 & $5\le n\le24$ & $n=25$: $\mathrm{NS},\mathrm{St}$ & $n\ge26$\\
7 & $6\le n\le19$ & $n=20$: $\mathrm{NS},\mathrm{St}$ & $n\ge21$\\
25 & $9\le n\le43$ & --- & $n\ge44$\\
29 & $10\le n\le47$ & $48\le n\le49$: $G(2,14,0)$ & $n\ge50$\\
30 & $10\le n\le46$ & $47\le n\le50$: $G(2,14,1)$ & $n\ge51$\\
100 & $16\le n\le83$ & $84\le n\le93$: $G(3,32,1)$ & $n\ge156$\\
 & & $94\le n\le155$: $G(2,49,1)$ & \\
\hline
\end{tabular}
\end{table}

\begin{figure}[ht]
\centering
\includegraphics[width=\textwidth]{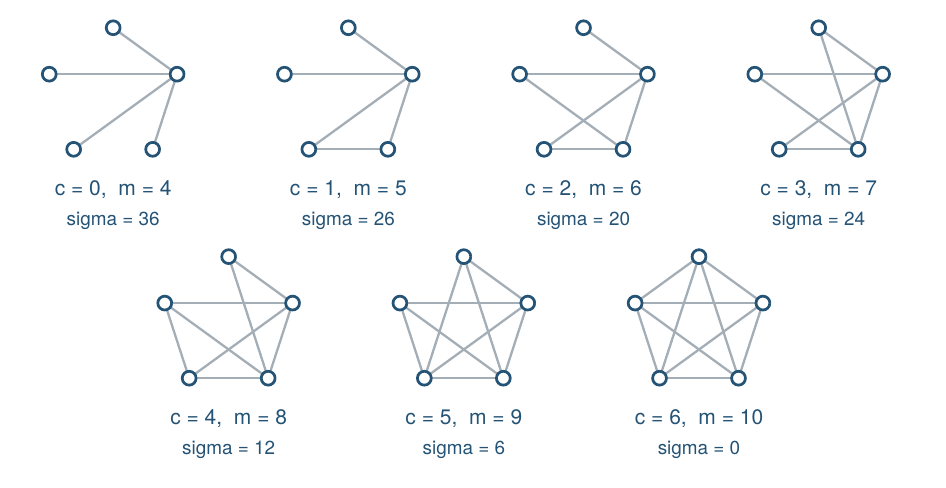}
\caption{All maximizers for $n=5$ (Observation \ref{Obs_Unimodal}), one for each feasible
cyclomatic number $c=0,\ldots,6$. Here $m=4+c$; each displayed
graph is the unique maximizer up to isomorphism.}
\label{Fig_Order5}
\end{figure}

\begin{observation}[Non-unimodality]
\label{Obs_Unimodal}Write $\Sigma(n,m)=\sigma_{\max}(n,m-n+1)$ 
when the second argument is the number of edges. This function is not unimodal
 in $m$: at $n=5$ its values for $m=4,5,\dots,10$ (Figure \ref{Fig_Order5}) are
\[%
36,\quad26,\quad20,\quad24,\quad12,\quad6,\quad0.%
\]
The first four values follow from Theorem \ref{Tm_Ali}; the remaining values 
follow from Theorem \ref{Tm_Family}. The decrease to $20$ 
followed by the increase to $24$ rules out unimodality. The global maximum 
over $m$ is described by the result of Abdo, Dimitrov and
Gutman~\cite{Abdo2018} recalled in the introduction; its edge counts are 
$m=kn-\binom{k+1}2$ for the clique sizes $k$ maximizing $k(n-k)(n-1-k)^2$. 
Hansen and M\'elot~\cite{Hansen2005} observed non-unimodality for the 
analogous Albertson extremal function.
\end{observation}

\section{Complements and strict partitions}\label{Sec_Encoding}

From now on we work with the complement, because of the following
identity: for a fixed complement, $\sigma$ is linear in $n$.

\begin{lemma}
\label{Lemma_Complement}Let $G$ be a graph with $n$ vertices and $m$ edges, 
let $H=\overline G$ and $r=\binom n2-m$. Then
\[%
\sigma(G)=n\,M_1(H)-4r^{2}-\sigma(H).%
\]

\end{lemma}

\begin{proof}
Write $h(v)=d_H(v)=n-1-d_G(v)$, so that $(d_G(u)-d_G(v))^2=(h(u)-h(v))^2$ for 
all $u,v$.
Summing over all $\binom n2$ pairs,
\[%
\sum_{\{u,v\}}(h(u)-h(v))^2 = n\sum_v h(v)^2-\Bigl(\sum_v h(v)\Bigr)^2 = %
n\,M_1(H)-4r^{2}.%
\]
The pairs split into edges of $G$, contributing $\sigma(G)$, and edges of $H$,
 contributing $\sigma(H)$.
\end{proof}

Let $r\ge1$ and $r=\binom t2+s$ with $0\le s<t$. All parts of a partition are
positive; if a construction below produces a part equal to $0$, this part is
deleted.

\subsection{Threshold complements and the cell formula}

A threshold graph $H$ without isolated vertices with $r$ edges is encoded by a
 strict partition $a_1>\dots>a_k\ge1$ of $r$:
its vertices are $1,\dots,a_1+1$ and $i<j$ are adjacent iff $i\le k$ and $j\le i+a_i$; so 
$a_i$ is the number of neighbours of $i$ coming later. Every such $H$ arises in this way: $H$ has a universal vertex (Section \ref{Sec_Prelim}), and deleting it together with the vertices that become isolated leaves a threshold graph without isolated vertices on at most $a_1$ vertices; by induction it has a strict partition $(a_2,\dots,a_k)$, and $a_2+1\le a_1$. Let 
$G=\overline{H\cup(n-a_1-1)K_1}$; the graph $G$ is connected exactly when 
$n\ge a_1+2$, equivalently $a_1\le n-2$; in that case its isolated padding 
vertices before complementation become universal vertices of $G$.
Put $\Phi_n(H)=nM_1(H)-\sigma(H)$, so that $\sigma(G)=\Phi_n(H)-4r^2$ by Lemma
 \ref{Lemma_Complement}.

The \emph{shifted diagram} of $H$ is the set of cells $(j,\ell)$, $1\le j\le
k$, $j\le\ell\le j+a_j-1$ (row $j$, level $\ell$); it has $r$ cells, and its
largest level is $a_1$. Write
$\psi_j(x)=\psi^{(n)}_j(x)=-x^3+(n-j+1)x^2+\bigl((4j-3)n-2j^2+j\bigr)x$.

\begin{lemma}[separable and cell formulas]
\label{Lemma_Sep}\label{Lemma_Cells}For every $n$,
\[%
\Phi_n(H)=2r^2+\sum_{j=1}^k\psi_j(a_j)=2r^2+\sum_{(j,\ell)}w_n(j,\ell),%
\]
the last sum over the cells, with
$w_n(j,\ell)=2n(\ell+j-1)-3\ell^2+4j\ell-3j^2-\ell+j$. In particular $M_1(H)=2\sum_{(j,\ell)}(\ell+j-1)$.
Moreover
\begin{equation}\label{For_CellsDiff}%
w_n(j+1,\ell)-w_n(j,\ell)=2n+4\ell-6j-2,\qquad %
w_n(j,\ell+1)-w_n(j,\ell)=2(n-2+2j-3\ell).%
\end{equation}
\end{lemma}
\begin{proof}
Induction on $k$; for $k=0$ both sides vanish. Write $H=K_1\vee H^{\prime}$
with $K_1$ the vertex $1$; $H^{\prime}$ has $r^{\prime}=r-a_1$ edges and,
after discarding isolated vertices (which changes neither $M_1$ nor $\sigma$),
partition $(a_2,\dots,a_k)$. As $d_H(1)=a_1$ and $d_H(v)=d_{H^{\prime}}(v)+1$
for $v\ne1$, we get $M_1(H)=M_1(H^{\prime})+4r^{\prime}+a_1(a_1+1)$ and
$\sigma(H)=\sigma(H^{\prime})+M_1(H^{\prime})-4(a_1-1)r^{\prime}+a_1(a_1-1)^2$,
so
\[%
\Phi_n(H)=\Phi_{n-1}(H^{\prime})+na_1(a_1+1)-a_1(a_1-1)^2+4(n+a_1-1)r^{\prime}.%
\]
By the induction hypothesis (at order $n-1$) and the shift identity
$\psi^{(n)}_j(x)=\psi^{(n-1)}_{j-1}(x)+4(n-1)x$,
$\Phi_{n-1}(H^{\prime})=2r^{\prime2}+\sum_{j\ge2}\psi_j(a_j)-4(n-1)r^{\prime}$.
Since $na_1(a_1+1)-a_1(a_1-1)^2=\psi_1(a_1)+2a_1^2$, the right-hand side is
$2(r^{\prime}+a_1)^2+\sum_j\psi_j(a_j)$. For the cells, $\psi_j(0)=0$, so
$\psi_j(a_j)=\sum_{x=0}^{a_j-1}\bigl(\psi_j(x+1)-\psi_j(x)\bigr)$, and the
summand with $x=\ell-j$ is $w_n(j,\ell)$. The coefficient of $n$ is $M_1(H)$,
and (\ref{For_CellsDiff}) follows from the definition of $w_n$.
\end{proof}

In the coordinates $u=\ell+j$, $v=\ell-j$ of a cell,
\begin{equation}\label{For_UV}%
w_n(j,\ell)=2n(u-1)-\tfrac12u^2-\tfrac12(5v^2+2v).%
\end{equation}

\subsection{Proof of the connectivity theorem}\label{Sec_Conn}

A finite set $D$ of cells $(j,\ell)$, $1\le j\le\ell$, is the shifted diagram
of a strict partition if and only if $(j,\ell)\in D$ implies
$(j,\ell-1)\in D$ for $\ell>j$ and $(j-1,\ell)\in D$ for $j>1$: the first
condition makes every row an interval starting at the diagonal, and the
second makes the rows consecutive and gives $e_{j-1}\ge e_j$ for the last
levels $e_j=j+a_j-1$, that is, $a_{j-1}>a_j$.

\begin{lemma}
\label{Lemma_Conn}Let $n\ge3$ and let $a$ be a strict partition of
$r\le\binom{n-1}2$ with $a_1=n-1$ and shifted diagram $D$. Then there is a
strict partition of $r$ with largest part at most $n-1$ whose shifted diagram
$D^{\ast}$ satisfies $\sum_{D^{\ast}}w_n>\sum_Dw_n$.
\end{lemma}

\begin{proof}
All cells have level at most $n-1$. Let $p\ge1$ be the number of cells of
level $n-1$. By the column condition they are $(j,n-1)$, $j\le p$, and by the
row condition the rows $j\le p$ are complete: they contain all $(j,\ell)$,
$j\le\ell\le n-1$. These rows have $\sum_{j\le p}(n-j)\le r$ cells, while
$\sum_{j\le n-2}(n-j)=\binom n2-1>\binom{n-1}2$; hence $p\le n-3$. The
triangle $T=\{(j,\ell):1\le j\le\ell\le n-2\}$ has
$\binom{n-1}2\ge r>r-p=|D\cap T|$ cells. Let $(q,\ell)$ be a cell of
$T\setminus D$ that is minimal for the coordinatewise order. Then $q>p$,
because the rows $j\le p$ are complete, and
$D^{\ast}=(D\setminus\{(p,n-1)\})\cup\{(q,\ell)\}$ satisfies both conditions
above, since $(p+1,n-1)\notin D$ and the cells $(q,\ell-1)$ ($\ell>q$) and
$(q-1,\ell)$ ($q>1$) lie in $T$ and precede $(q,\ell)$, so they lie in $D$
by minimality; their level is at most $n-2$, so they differ from $(p,n-1)$.
By (\ref{For_CellsDiff}), $w_n(j+1,\ell)-w_n(j,\ell)=2n+4\ell-6j-2\ge2n+2-2j>0$
for $j<\ell\le n-1$, so $w_n(q,\ell)>w_n(p,\ell)$. The second formula in
(\ref{For_CellsDiff}) is decreasing in $\ell$, so $\ell\mapsto w_n(p,\ell)$
is concave, and summing it over $p\le\ell\le n-2$ gives
$w_n(p,n-1)-w_n(p,p)=-(n-1-p)(n-2-p)<0$. Hence $w_n(p,\ell)>w_n(p,n-1)$ for
$p\le\ell\le n-2$, and
$\sum_{D^{\ast}}w_n-\sum_Dw_n=w_n(q,\ell)-w_n(p,n-1)>0$.
\end{proof}

\begin{proof}[Proof of Theorem \ref{Tm_A}]
Let $G$ maximize $\sigma$ among all graphs with $n$ vertices and $m\ge n-1$
edges. By Theorem \ref{Tm_B} with $\alpha=0$, $G$ is threshold, and so is
$\overline G$, which has $r=\binom n2-m\le\binom{n-1}2$ edges. Suppose that
$G$ is disconnected. Then $G$ has an isolated vertex (Section
\ref{Sec_Prelim}), so $\overline G$ has a vertex of degree $n-1$; moreover
$n-1\le m\le\binom{n-1}2$, so $n\ge4$ and Lemma \ref{Lemma_Conn} applies.
Hence $\overline G$ has no isolated vertices, and it is the graph $H$ of a
strict partition $a$ of $r$ with $a_1=n-1$. By Lemmas \ref{Lemma_Complement}
and \ref{Lemma_Cells}, $\sigma(G)=\sum_Dw_n-2r^2$. Let $a^{\ast}$ and
$D^{\ast}$ be as in Lemma \ref{Lemma_Conn}, and let $H^{\ast}$ be the graph of
$a^{\ast}$; it has $a^{\ast}_1+1\le n$ vertices. Then
$G^{\ast}=\overline{H^{\ast}\cup(n-a^{\ast}_1-1)K_1}$ has $n$ vertices, $m$
edges and $\sigma(G^{\ast})=\sum_{D^{\ast}}w_n-2r^2>\sigma(G)$, a
contradiction. So $G$ is connected. Consequently the maximum of $\sigma$ over
all graphs with $n$ vertices and $m$ edges is attained by connected graphs,
so it equals the maximum over connected graphs, and every connected maximizer
is a maximizer over all graphs, hence threshold. A connected threshold graph
has a universal vertex (Section \ref{Sec_Prelim}), so its maximum degree is
$n-1$, and every vertex of maximum degree is universal.
\end{proof}

\subsection{The candidates through their complements}\label{Sec_Members}

For $h\ge1$, $q\ge0$ and $0\le i<h$ let $H(h,q,i)$ be the graph obtained from
$K_h\vee\overline{K_q}$ by adding a vertex $w$ adjacent to exactly $i$ clique
vertices (no extra vertex if $i=0$). It has $\binom h2+hq+i$ edges and
$v_h=h+q+[i>0]$ vertices, none of them isolated if it has an edge. By
Definition \ref{Def_Cand}, the non-adjacent pairs of $G_n(h,q,i)$ are exactly
the edges of a copy of $H(h,q,i)$ on $X\cup Q\cup\{w\}$, with $X$ as the
clique; hence
\[
G_n(h,q,i)=\overline{\,H(h,q,i)\cup(n-v_h)K_1\,}.
\]
For $1\le h\le t$ let $H_h=H(h,q_h,i_h)$, with $q_h$ and $i_h$ as in Section
\ref{Sec_Conj} ($q_h\ge1$ for $h\le t-1$, $q_t=0$); we write $q,i$ when $h$ is
fixed.
Ordering the vertices as: the $i$ centres adjacent to $w$, the other $h-i$ 
centres, the $q$ leaves, and $w$ when $i>0$, we see that $H_h$ has the 
partition with parts $h+q+1-j$ ($j\le i$) and $h+q-j$ ($i<j\le h$). Thus
\[%
D_h=\{(j,\ell):1\le j\le h,\ j\le\ell\le q+h-1\}\cup\{(j,q+h):1\le j\le i\},%
\]
the first $r$ cells of the strip $\{j\le h\}$ in the order ``by level, inside 
a level by row''.
$H_h$ has the degrees $q+h$ ($i$ times), $q+h-1$ ($h-i$ times), $h$ ($q$
times) and $i$ (once if $i>0$). Hence $M_h=M_1(H_h)$ and
$\sigma_h=\sigma(H_h)$ for the numbers of Section \ref{Sec_Conj}; the four
terms of $\sigma_h$ come from the edges between the two kinds of centres,
from the two kinds of centres to the leaves, and at $w$. $H_h$ has
$v_h=h+q+[i>0]=a_1+1$ non-isolated vertices. Member $h=1$ is the star
($M_1=r(r+1)$, $\sigma_1=r(r-1)^2$); member $h=t$ is $H(t,0,s)=QC(r)$, and
so is member $h=t-1$ ($H(t-1,1,s)$, resp.\ $H(t-1,2,0)$ for $s=t-1$, is the
same graph). By the definition in Section \ref{Sec_Recursive}, both give
$\mathrm{NS}(n,c)$, with
$M_{\mathrm{NS}}=t(t-1)^2+s(2t-1)+s^2$ and $\sigma_{\mathrm{NS}}=s(t-s)(t-s+1)$. Put 
$L_h(n)=nM_h-\sigma_h$.
Member $h$ is \emph{feasible} at $n$ if $v_h\le n-1$.

\begin{lemma}\label{Lemma_Values}
If $v_h\le n-1$, then $\sigma(G_n(h,q_h,i_h))=L_h(n)-4r^2=W_h(n)$.
\end{lemma}
\begin{proof}
Apply Lemma \ref{Lemma_Complement} to the complement $H_h\cup(n-v_h)K_1$,
whose $M_1$ and $\sigma$ are those of $H_h$.
\end{proof}

\begin{lemma}
\label{Lemma_Shape}The largest level $a_1$ of $D_h$ is non-increasing in $h$; 
hence $v_{h+1}\le v_h$ and $\mathrm{NS}$ is feasible whenever some member is.
For $r\ge4$, also $M_1-M_h=2p(H_h)>0$ for $2\le h\le t$.
\end{lemma}
\begin{proof}
The strip $\{j\le h\}$ has $\min(\ell,h)$ cells in level $\ell$, so the number
 of its cells of level $\le L$ is non-decreasing in $h$; $a_1$ is the least 
$L$ for which it is $\ge r$.
By Lemma \ref{Lemma_M1p}, $M_1(H)=r(r+1)-2p(H)$ where $p$ counts pairs of 
disjoint edges. A graph without two disjoint edges is a star or a triangle 
(plus isolated vertices); $H_h$ ($h\ge2$, $r\ge4$) has two vertices of degree 
$\ge2$ and $r\ge4$ edges, so it is neither.
\end{proof}

In terms of $\rho=hq+i=r-\binom h2$, the definitions give
\begin{equation}\label{For_Rho}%
hM_h=\rho^2+h(3h-2)\rho+h^2(h-1)^2-i(h-1)(h-i),%
\end{equation}

\[%
h^2\sigma_h=\rho(\rho-h)^2+i(h-i)\bigl(h^3-h^2i+h^2-2hi+2h\rho-h-2i+3\rho\bigr).%
\]
\section{Proof of the family classification}\label{App_HypL}\label{Pr_Family}

This section proves Theorem \ref{Tm_Induction}, the remaining ingredient of
Theorem \ref{Tm_Family}. For $r\le3$ all strict partitions ($\emptyset$, $(1)$,
$(2)$, $(3)$, $(2,1)$) are family partitions. Only Case~2 of Theorem \ref{Tm_K} with a
large gap relies on the computer verification of Appendix \ref{App_CertK2}.

\emph{Outline.} We argue by induction on the number of parts of an optimal partition. By the exchange lemmas below, a non-family optimum has a gap of size at least $4$ above a ``light'' block $B$. When $B$ is created, the part below it is a family partition $F$; there a balanced competitor with one more row beats the partition (Lemma~K), unless $F$ is a single part or $(2,1)$, which is handled by the capped two-block lemma.

\subsection{Capped problems and exchange lemmas}

Recall from Section \ref{Sec_Encoding} the encoding of a threshold graph by 
a strict partition $a=(a_1>\dots>a_k\ge1)$ of $r$, with 
$\Psi_n(a)=\sum_j\psi_j(a_j)$, $\psi_j(x)=-x^3+(n-j+1)x^2+((4j-3)n-2j^2+j)x$, 
and let $\mu_j(x)=\psi_j(x+1)-\psi_j(x)$.
Thus $\sigma(G)=\Psi_n(a)-2r^2$, and one checks that
\begin{equation}\label{For_I12}%
\mu_j(x+1)-\mu_j(x)=2(n-j-2-3x),\qquad %
\mu_{j+1}(x)-\mu_j(x+1)=4(x+1)+2(n-j-1).%
\end{equation}

By Lemma \ref{Lemma_Sep}, maximizing $\sigma$ over connected threshold graphs
with $m=\binom n2-r$ edges is the problem of maximizing $\Psi_n$ over strict
partitions of $r$ with $a_1\le n-2$. (Equivalently, one minimizes the cost
$\mathcal C_n(H)=2n\,p(H)+\sigma(H)$ of the complement $H$:
$\Psi_n=nr(r+1)-2r^2-\mathcal C_n$ by Lemma \ref{Lemma_M1p}.) In $P(n,r,m)$ and $V(n,r,m)$ the letter $m$ denotes a bound on the largest
part: for $1\le m\le n-2$, $P(n,r,m)$ is
the problem of maximizing $\Psi_n(a)$ over strict partitions of $r$ with
$a_1\le m$, and $V(n,r,m)$ is its value (for $r=0$ the empty partition, of
value $0$). Write $a_{k+1}=0$ and $g_u=a_u-a_{u+1}$ for the gaps. The
\emph{family} consists of the partitions whose gaps $g_u$, $u<k$, are all $1$
except at most one equal to $2$; these are exactly the partitions of the
graphs $H(h,q,i)$ (Section \ref{Sec_Members}).

\begin{lemma}[exchange lemmas]
\label{Lemma_Exch}Let $a$ be optimal for some $P(n,r,m)$. Then (1) no gap 
$g_u$ with $u<k$ equals $3$; (2) between two gaps equal to $2$ there is a gap 
$\ge4$; (3) every gap $g_u\ge4$, $u<k$, satisfies $3(a_{u+1}+1)<n-u-2$.
\end{lemma}
\begin{proof}
The moves $a_u\mapsto a_u-1$, $a_{u+1}\mapsto a_{u+1}+1$ (resp.\ $a_u\mapsto %
a_u-1$, $a_{v+1}\mapsto a_{v+1}+1$) keep the sum, the strictness and never 
raise $a_1$, so they stay feasible for every cap. Let $g=g_u\ge3$ and
$y=a_{u+1}$. The first move changes $\Psi_n$ by
$\Delta=\mu_{u+1}(y)-\mu_u(y+g-1)$, and expanding gives
\[%
2\Delta=(g-1)(10y+5g-3)-(g-3)(4n-4u-2y-g-1).%
\]
For $g=3$ this is $\Delta=10(y+1)+2>0$, which proves (1). If two gaps equal to $2$ have no gap $\ge4$ between them, then by (1) we may take them at $u<v$ with only $1$-gaps between them, and the second move
gains, by (\ref{For_I12}), $\sum_{j=u}^{v-1}[4(a_{j+1}+1)+2(n-j-1)]+10(a_{v+1}+1)+2>0$.
If $g\ge4$ and $3(y+1)\ge n-u-2$, then $4(n-u)\le12y+20<12y+6g-2$, that is,
$4n-4u-2y-g-1<10y+5g-3$, and so $\Delta>0$. This proves (3).
\end{proof}

Let $a=(T,B)$ denote the partition whose parts are the parts of $T$ followed by the parts of $B$, where $B$ is nonempty; $T$ consists of the first $l$ parts, $g_l\ge4$ and 
$B=(a_{l+1},\dots)$; call $a$ \emph{light} if $3(a_{l+1}+1)<n-l-2$. By Lemma 
\ref{Lemma_Exch}, an optimal partition that is not in the family has a gap 
$\ge4$ above a light block; such optima are treated in Theorem \ref{Tm_Induction}. We write $\psi_j^{(n)}$ when the dependence on $n$ matters. The shift identity
\begin{equation}\label{For_Shift}%
\psi^{(n)}_j(x)=\psi^{(n-1)}_{j-1}(x)+4(n-1)x%
\end{equation}

gives, for $a=(x,a^{\prime})$, 
$\Psi_n(a)=\psi^{(n)}_1(x)+\Psi_{n-1}(a^{\prime})+4(n-1)(r-x)$; hence:

\begin{lemma}[tail optimality]
\label{Lemma_Tail}If $a=(x,a^{\prime})$ is optimal for $P(n,r,m)$ with $x\le %
m\le n-2$ and $a^{\prime}$ is nonempty, then $a^{\prime}$ is optimal for
$P(n-1,r-x,x-1)$.
\end{lemma}

\subsection{The three ingredients}

We do not distinguish between a family graph and its strict partition.
For a family partition write $F=H(h,q,i)$ (as in Section \ref{Sec_Encoding}), $F=(F_1,\ldots,F_h)$, $f=\sum_{j=1}^h F_j$ and $f_1=F_1$, 
and let $H_{h}(r)$ denote the family member with $h$ parts and sum $r$. For 
$f$ and $z$ let $g(f,z-1)$ be the lexicographically largest strict partition 
of $f$ with largest part $\le z-1$.

\begin{lemma}[balanced partitions have the smallest top]
\label{Lemma_Mintop}Let $a$ be a strict partition of $r$ with $h+1$ parts.
Its largest part is at least that of $H_{h+1}(r)$.
\end{lemma}
\begin{proof}
If the parts are $a_1>\dots>a_{h+1}$ then $r\le\sum_{s=0}^h(a_1-s)$, i.e., 
$a_1\ge\lceil(r+\binom{h+1}2)/(h+1)\rceil$, and with 
$r=\binom{h+1}2+(h+1)q^{\prime}+i^{\prime}$, $0\le i^{\prime}\le h$, this 
bound equals $q^{\prime}+h+[i^{\prime}>0]$, the top of $H_{h+1}(r)$.
\end{proof}

For a family partition $F$ with $h\ge2$ parts and sum $f$, other than
$(2,1)$, define the star crossover
\[
y_h(f)=\frac{f(f-1)^2-\sigma(F)}{f(f+1)-M_1(F)}.
\]
Here $\sigma(F)$ and $M_1(F)$ are the indices of its associated graph;
the denominator is $2p(F)$ by Lemma \ref{Lemma_M1p}, and $p(F)>0$ as in the
proof of Lemma \ref{Lemma_Shape} ($F$ has $f\ge4$ edges and two vertices of
degree $\ge2$).

\begin{theorem}[Lemma~K]
\label{Tm_K}Let $h\ge2$, let $F\not =(2,1)$ be a family partition with $h$ 
parts, $z\ge f_1+4$ and $N\ge z+2$. If $\Psi_{N-1}(F)\ge\Psi_{N-1}(g(f,z-1))$,
 then $\Psi_N(H_{h+1}(z+f))>\Psi_N((z,F))$.
\end{theorem}

\begin{theorem}[capped two-block lemma, (S2$^{\ast}$)]
\label{Tm_S2star}Let $a=(x,x-1,\dots,x-l+1,B)$ be a strict
partition of $r$, with positive integers $x,l$, and either $B=(y)$,
$y\ge1$, $G=x-l+1-y\ge4$, or $B=(2,1)$, $G_2=x-l-1\ge4$.
Assume that $a$ is light and optimal for $P(n,r,x)$, with $x\le n-2$.
Then $x\le n-3$ and $V(n,r,x+1)>V(n,r,x)$.
\end{theorem}

We now prove Theorem \ref{Tm_K}.

Throughout, $h\ge2$ and $F=H(h,q,i)\ne(2,1)$, with $q\ge1$ and $0\le i\le h-1$. Put
$e=[i>0]$, $L_0=q+h$, so that $f=\binom h2+hq+i$ and $f_1=L_0-1+e$. Let $z\ge f_1+4$,
$N\ge z+2$, $a=(z,F)$ and $R=z+f$.
In the diagram of $a$, row $1$ occupies the levels $1,\dots,z$, and row $j$
($2\le j\le h+1$) occupies the levels $j,\dots,e_j$, where $e_j=L_0+[\,j\le i+1\,]$.
Write $T=z-L_0$ and
\[
T+i=(h+1)P+K,\qquad 0\le K\le h .
\]
The gap $G=z-f_1$ equals $T+1-e$. We call it \emph{small} if $4\le G\le h+2-e$, that is,
if $P=0$, or if $P=1$ and $K\le i$. We call it \emph{large} if $G\ge h+3-e$, that is, if
$T\ge h+2$; equivalently, $P\ge2$, or $P=1$ and $K\ge i+1$.
Put $D_H(N)=\Psi_N(H_{h+1}(R))-\Psi_N(a)$ and
$E(N)=\Psi_{N-1}(F)-\Psi_{N-1}(g(f,z-1))$.

\begin{lemma}[a simpler competitor]\label{Lk_Cstar}
Let $P\ge1$ and $C^\ast=(L_0+P+K,\,L_0+P-1,\,L_0+P-2,\dots,L_0+P-h)$. Then $C^\ast$ is a
strict partition of $R$ with largest part at most $z$, and for every $N$,
\[
\Psi_N(H_{h+1}(R))-\Psi_N(C^\ast)=K(K-1)(5L_0+5P+1)\ \ge0 .
\]
\end{lemma}

\begin{proof}
In the diagram of $C^\ast$, row $1$ ends at level $L_0+P+K$ and rows $2,\dots,h+1$ end
at level $L_0+P$. Hence $|C^\ast|=(h+1)(L_0+P)+K-\binom{h+1}2=R$.
By the level-order description of $H_{h+1}(R)$, its rows $1,\dots,K$ end at level
$\lambda=L_0+P+1$ and its other rows end at level $L_0+P$. So $H_{h+1}(R)$ arises from
$C^\ast$ by moving the cell $(1,\lambda+j-1)$ to $(j,\lambda)$ for $2\le j\le K$. By Lemma
\ref{Lemma_Cells}, each move changes $\Psi_N$ by
$w_N(j,\lambda)-w_N(1,\lambda+j-1)=(j-1)(10\lambda-8)$, which does not depend on $N$.
Summing over $j$ gives the formula.
\end{proof}

Put $D^\ast(N)=\Psi_N(C^\ast)-\Psi_N(a)$. By Lemma \ref{Lk_Cstar}, $D_H\ge D^\ast$.

\begin{lemma}[slope]\label{Lk_Slope}
$D^\ast(N)=\sigma^\ast N+c^\ast$ with
$\sigma^\ast=-(h+1)P\bigl(h(P-1)-2i\bigr)-2K(hP-i)-2i(i+1)$.
If the gap is large, then $\sigma^\ast<0$.
\end{lemma}

\begin{proof}
$C^\ast$ arises from $a$ by deleting the top $hP-i$ cells of row $1$ and adding the cells
$(j,\ell)$ with $2\le j\le h+1$ and $e_j<\ell\le L_0+P$. Summing the $N$-coefficients
$2(\ell+j-1)$ of Lemma \ref{Lemma_Cells} over these cells, and using
$T+i=(h+1)P+K$, gives $\sigma^\ast$. Note that $hP-i>0$.
If $P\ge3$, then $h(P-1)\ge2h>2i$, and every term of $\sigma^\ast$ is non-positive, the
first one negative.
If $P=2$, then $\sigma^\ast=-2\bigl[(h-i)^2+(h-i)+K(2h-i)\bigr]$.
If $P=1$, then $\sigma^\ast=-2(h-i)(K-i)$, and $K\ge i+1$ for a large gap.
\end{proof}

\begin{lemma}[window]\label{Lk_Window}
If the gap is large, then $D_H(N)\ge D^\ast(N)>0$ for all $N\le z+2L_0+6$.
\end{lemma}

\begin{proof}
By Lemma \ref{Lk_Slope} it suffices to treat $N=z+2L_0+6$.
Summing the cell weights over the cells in which $C^\ast$ and $a$ differ gives
\begin{align*}
V_0:=D^\ast(z+2L_0)&=5L_0A+K^2(Ph-i)+KB_K+2i(i+1)^2\\
&\quad+(h+1)P\bigl[P^2h+P(h^2+2h-i)-(h+i)(h+2)-i^2\bigr],
\end{align*}
where $A=Ph(h+1)-i(i+1)>0$ and $B_K=3P^2h+Ph(h+1)-2Pi-i(i+2)>0$.
The value needed, $V_0+6\sigma^\ast$, is positive by Appendix \ref{Lk_AppA}.
\end{proof}

\begin{lemma}[small gaps]\label{Lk_Small}
If $4\le G\le h+2-e$, then $\Psi_N(H_{h+1}(R))>\Psi_N(a)$ for every $N\ge z+2$.
\end{lemma}

\begin{proof}
Let $\bar s=h$ if $i=0$ and $\bar s=i$ if $i>0$. In the diagram of $a$, row $1$ ends at level
$z=f_1+G$, rows $2,\dots,\bar s+1$ end at level $f_1+1$ and the other rows at level $f_1$.
Note that $f_1\ge L_0-1\ge h$. Let $\mu=\max(0,\bar s+G-h-1)$. Move the cell $(1,f_1+1+\tau)$
to $(\tau,f_1+2)$ for $2\le \tau\le \mu$ (moves of the first kind), and to $(\bar s+1+\tau-\mu,f_1+1)$
for $\mu<\tau\le G-1$ (second kind).
The resulting diagram consists of all cells of the strip $\{j\le h+1\}$ of level at
most $f_1$, the first $\min(h+1,\bar s+G)$ cells of level $f_1+1$ and the first $\mu$ cells of
level $f_1+2$. These are the first $R$ cells of the strip in level order, so the result is
$H_{h+1}(R)$ (Section \ref{Sec_Members}).
Write $u=\ell+j$ and $v=\ell-j$, so that $w_N=2N(u-1)-u^2/2-\chi(v)$ with
$\chi(v)=(5v^2+2v)/2$ by (\ref{For_UV}). By Lemma \ref{Lemma_Cells}, a move from
$(j,\ell)$ to $(j',\ell')$ changes $\Psi_N$ by
\[
(u'-u)\bigl(2N-(u+u')/2\bigr)+\chi(v)-\chi(v').
\]
Here $\chi$ is increasing for $v\ge0$, and in both kinds $0\le v'<v$. For the moves of the
first kind $u'=u$, so such a move changes $\Psi_N$ by $\chi(v)-\chi(v')>0$. Moves of
the second kind occur only if $i>0$ (for $i=0$, $\mu=G-1$); then $G\le h+1$, so $\mu\le \bar s$ and $u'-u=\bar s-\mu\ge0$;
moreover $u\le z+1$ and $u'\le h+f_1+2\le2f_1+2<2z$, so $u+u'<4N$. Hence
every move increases $\Psi_N$, and $\Psi_N(H_{h+1}(R))>\Psi_N(a)$, since $G\ge4$ gives at
least one move.
\end{proof}

\begin{lemma}[star crossover]\label{Lk_Ystar}
Let $F\ne(2,1)$ be a family partition with $h\ge2$ parts, other than $(3,2,1)$ and
$(4,3,2,1)$. Then $y_h(f)\le f+2L_0+6$.
\end{lemma}

\begin{proof}
We have $y_h(f)-f=(fM_1(F)-\sigma(F)-3f^2+f)/(2p(F))$, with $2p(F)=f(f+1)-M_1(F)>0$.
So the claim is equivalent to $Y\ge0$, where
\[
Y=4\bigl[(2L_0+6)(f(f+1)-M_1(F))-(fM_1(F)-\sigma(F)-3f^2+f)\bigr]
\]
is a polynomial in $(h,q,i)$, by the closed forms of $M_h$ and $\sigma_h$.
Its $i^2$-coefficient is $-2(h^2+2hq+7h+8q-6)<0$, so $Y$ is concave in $i$ and it
suffices to treat $i=0$ and $i=h-1$.
We have $Y(h,q,0)=h(h-1)P_0^\ast$ and $Y(h,q,h-1)=(h-1)P_1^\ast$ with
\begin{align*}
P_0^\ast&=3h^2+2hq^2+10hq-23h+4q^3+8q^2-60q+34,\\
P_1^\ast&=h^3+2h^2q^2+6h^2q-5h^2+4hq^3+12hq^2-16hq-10h-4q^2-20q+32 .
\end{align*}
Substituting $h=h_0+a$, $q=q_0+b$ gives polynomials in $a,b$ with non-negative
coefficients and positive constant term: for $P_1^\ast$ with $(h_0,q_0)=(2,1)$, and for
$P_0^\ast$ with $(h_0,q_0)\in\{(2,3),(3,2),(5,1)\}$ (Appendix \ref{Lk_AppC}).
The remaining pairs are as follows.
For $(h,q)=(2,1)$, only $i=1=h-1$ occurs.
For $(h,q)=(2,2)$, $P_0^\ast=0$.
For $(h,q)=(3,1)$ and $(4,1)$, $Y<0$ only for $i=0$, that is, for $F=(3,2,1)$ and
$(4,3,2,1)$: here $Y(3,1,1)=48$, $Y(3,1,2)=64$, $Y(4,1,1)=216$, $Y(4,1,2)=336$ and
$Y(4,1,3)=240$.
\end{proof}

\begin{lemma}[greedy partition in Case~2]\label{Lk_Greedy}
If $f\ge z-1$, then $g(f,z-1)=(z-1,z-2,\dots,z-k,y)$ with $1\le k\le h-1$ and
$0\le y\le z-k-2$.
\end{lemma}

\begin{proof}
The greedy rule takes the parts $z-1,z-2,\dots$ as long as the remainder allows, and then
takes the remainder $y$. Here $y\le z-k-2$, since otherwise the staircase would continue,
and $k\ge1$ since $f\ge z-1$.
If $k\ge h$, then $f\ge h(z-1)-\binom h2\ge h(q+h+2)-\binom h2$, because
$z-1\ge f_1+3\ge q+h+2$. This gives $i=f-hq-\binom h2\ge3h$, a contradiction.
\end{proof}

\begin{proof}[Proof of Theorem \ref{Tm_K}]
Small gaps are settled by Lemma \ref{Lk_Small}, so we assume that the gap is large.

\emph{Case 1: $f\le z-1$.} Then $g(f,z-1)=(f)$, and by Lemmas \ref{Lemma_Sep}
and \ref{Lemma_M1p},
$\Psi_n(F)-\Psi_n((f))=-2p(F)(n-y_h(f))$ with $p(F)>0$. So the hypothesis says
$N\le y_h(f)+1$.
If $F\notin\{(3,2,1),(4,3,2,1)\}$, then Lemma \ref{Lk_Ystar} and $z\ge f+1$ give
$N\le z+2L_0+6$, and Lemma \ref{Lk_Window} gives $D_H(N)>0$.
For $F=(3,2,1)$ we have $N\le y_3(6)+1=26$ and $L_0=4$; for $F=(4,3,2,1)$ we have
$N\le y_4(10)+1=28$ and $L_0=5$. In both cases $N\le z+2L_0+6$ if $z\ge12$, and
Lemma \ref{Lk_Window} applies. A large gap means $z\ge f_1+h+3$, so there remain
$z\in\{9,10,11\}$ for $(3,2,1)$ and $z=11$ for $(4,3,2,1)$. Direct evaluation gives
$D^\ast(26)=222,210,216$ and $D^\ast(28)=500$, respectively. Since $D^\ast$ is
decreasing (Lemma \ref{Lk_Slope}), $D_H(N)\ge D^\ast(N)>0$ for all admissible $N$.

\emph{Case 2: $f\ge z-1$.} By Lemma \ref{Lk_Greedy},
$g=g(f,z-1)=(z-1,\dots,z-k,y)$ with $1\le k\le h-1$ and $0\le y\le z-k-2$.
Write $D_H(N)=\alpha N+\beta$ and $E(N)=\gamma N+\delta$. It suffices to show
$\gamma<0$, $D_H(z+2)>0$ and $\alpha\delta-\beta\gamma>0$: then the hypothesis
means $N\le N_g=-\delta/\gamma$, and
$D_H(N_g)=(\alpha\delta-\beta\gamma)/(-\gamma)>0$; as $D_H$ is affine and
$D_H(z+2)>0$, $D_H$ is positive on $[z+2,N_g]$. These three polynomial
inequalities are verified by computer; see Appendix \ref{App_CertK2}.

In all cases $\Psi_N(H_{h+1}(R))>\Psi_N((z,F))$.
\end{proof}

\begin{proof}[Proof of Theorem \ref{Tm_S2star}]
First exclude small gaps. If $B=(y)$ and $4\le G\le l+2$, the feasible family 
member $H_{l+1}(r)$ has top at most $x$ and gain $(G-2)(G-1)(5(x-l)-4)>0$. If 
$B=(2,1)$ and $4\le G_2\le l+3$, its gain is $(G_2-1)(5G_2^2-19G_2+6)>0$. 
Hence a capped optimum has $G\ge l+3$, or $G_2\ge l+4$, respectively.

\emph{The singleton tail with $y\ge l$.} Consider
\[%
a^-=(x-1,\dots,x-l,y+l),\qquad%
a^+=(x+1,\dots,x-l+2,y-l),%
\]
deleting a zero last part. The first partition is feasible under cap $x$; the 
second is feasible under cap $x+1$ provided $x\le n-3$. With
$E=3(x+y)-2n-l$, direct expansion gives
\[%
\Psi_n(a^-)-\Psi_n(a)=l\bigl[(E+6)(G-l-2)+(5l-4)G+5(l+1)y+9\bigr].%
\]
Since $G\ge l+3$, this is positive if $E\ge-6$. Capped optimality therefore
forces $E\le-7$, that is, $3(x+y)\le2n+l-7$, which also excludes $x=n-2$.
Thus $x\le n-3$.

Put $g(s)=\sum_{j=1}^l\psi_j(x-j+1+s)+\psi_{l+1}(y-ls)$ for $s\in\{-1,0,1\}$. 
Direct expansion gives
\[%
g(1)+g(-1)-2g(0)=2Q,\qquad%
Q=l(n-3x+l-1)+l^2(n-l-3y).%
\]
The preceding inequality and lightness imply, respectively, 
$n-3x+l-1\ge3y-n+6$ and $n-3y\ge l+6$. Consequently
\[%
Q/l\ge(l-1)(n-3y)-l^2+6\ge5l>0.%
\]
Since $g(-1)\le g(0)$ by capped optimality, $g(1)>g(0)$. Thus $a^+$ is the 
required improvement.

\emph{The remaining tails.} If $B=(y)$ with $1\le y<l$, or $B=(2,1)$, the
conclusion is Proposition \ref{S2h_Prop} in Section \ref{Sec_S2tails}.
\end{proof}

\begin{remark}
The move $U_1$ (raise the top by one, lower the last part by one) does not
always improve $a$: $a=(43,42,\dots,36,22)$ is the optimum of $P(316,338,43)$ and
 $\Psi_{316}(U_1a)-\Psi_{316}(a)=-2$; there $y=22\ge l=8$, and the improving
move is $a^+=(44,\dots,37,14)$ from the proof above, with gain $36104$.
\end{remark}

\subsection{The remaining tails of the capped two-block lemma}\label{Sec_S2tails}

Let $a$ be as in Theorem \ref{Tm_S2star}, light and optimal for $P(n,r,x)$ with $x\le n-2$, and let $B=(y)$ with $1\le y<l$ and $G\ge l+3$, or
$B=(2,1)$ with $G_2\ge l+4$. Put $b=y$, respectively $b=3$, so that
$r=lx-\binom l2+b$, and write
\[
x-l-b=(l+1)k-i,\qquad k\ge1,\quad 0\le i\le l .
\]
The small-gap step above is exactly the case $k=1$; hence $k\ge2$, and
$x\ge2l+2+b$ for $B=(y)$, $x\ge2l+5$ for $B=(2,1)$. Since
$\Psi_n(c)=nM_1-\sigma-2r^2$ for every partition $c$ of $r$
(Lemma \ref{Lemma_Sep}), it suffices to compare $nM_1-\sigma$ of the corresponding graphs. The graph of $a$ is the join of $l$ universal vertices
(degree $x$) with the disjoint union of a star $K_{1,y}$, respectively a triangle, and
isolated vertices; its degrees are $x$ ($l$ times), $l+y$, $l+1$ ($y$
times), $l$ ($x-l-y$ times), respectively $x$ ($l$ times), $l+2$
($3$ times), $l$ ($x-l-2$ times).

\begin{lemma}[the moves]\label{S2h_Moves}
Let $Ua$ be the partition with top $x+1$ defined as follows: for $B=(y)$,
$Ua=(x+1,\dots,x-y+2,x-y,\dots,x-l+1)$; for $B=(2,1)$ and $l\ge2$,
$Ua=(x+1,x,x-2,\dots,x-l+1,1)$; for $B=(2,1)$ and $l=1$, $Ua=(x+1,2)$.
Then $\Psi_n(Ua)-\Psi_n(a)$ is $y\,(2(x-2l)n-N)$, $4(x-2l-1)n-N$, and
$2(x-4)n-N$, respectively, with
\begin{gather*}
N=3(x+1)^2+(x+1)-2l^2-2l-2-(y+1)(2x+l+1),\\
N=6x^2+2x-4l^2-14l-8,\qquad N=3x^2+3x-16 .
\end{gather*}
In each case the gain is increasing in $n$, negative at $n=x+2$, and vanishes
at a unique $n_U>x+2$.
\end{lemma}

\begin{proof}
$Ua$ arises from $a$ by adding the cells $(j,x+1)$, $j\le y$ (resp.\ $j\le2$,
resp.\ $j=1$) and deleting the cells of the last row(s) (resp.\
$(l+1,l+2),(l+2,l+2)$, resp.\ $(3,3)$); summing $w_n$ (Lemma
\ref{Lemma_Cells}) gives the formulas. The slopes are positive since
$x\ge2l+3$. With $x=2l+2+y+s'$ ($s'\ge0$),
$-(2(x-2l)(x+2)-N)=10l^2+8ls'+3ly+23l+s'^2+5s'-y^2+7>0$ as $y<l$; for the
triangle, $-(4(x-2l-1)(x+2)-N)=2(x(x-1)+4lx-2l^2+l)>0$, and for $l=1$,
$-(2(x-4)(x+2)-N)=x^2+7x>0$.
\end{proof}

Let $t\ge2$ and $0\le s\le t-1$ be defined by $r=\binom t2+s$; then $QC(r)$
has top $t-1+[s>0]\le t$. Put $\delta=t+l-x$.

\begin{lemma}[the clique competitor]\label{S2h_QC}
Let $l\ge2$. If $\delta\ge2$, then $\Psi_n(QC(r))>\Psi_n(a)$ for every $n\ge1$, and $QC(r)$
has top at most $x-1$.
\end{lemma}

\begin{proof}
Put $\theta =t-l$ (so $\theta =\delta+x-2l\ge\delta+b+2\ge b+4$) and $A=l(x-t)=l(l-\delta)$.
For $B=(2,1)$, $a$ arises from the partition with $B=(3)$ by moving the cell
$(l+1,l+3)$ to $(l+2,l+2)$. This keeps $\ell+j$, hence $M_1$ (Lemma
\ref{Lemma_Cells}), and by (\ref{For_UV}) it raises $\Psi_n$ by
$\chi(2)-\chi(0)=12$ for every $n$, where $\chi(v)=(5v^2+2v)/2$. So we may write $y=b$ in both cases. Using
$2r=t(t-1)+2s=2lx-l^2+l+2y$, the formulas $M_{\mathrm{NS}}=t(t-1)^2+s(2t-1)+s^2
=2r(t-1)+s(s+1)$ and the degrees of $a$ give, by direct expansion,
\begin{equation}\label{S2h_MQC}
M_{\mathrm{NS}}-M_1(a)=A\delta-\alpha\beta,\qquad
\alpha=A-\tfrac{(\theta-1)(\theta-2)}2,\quad \beta=\tfrac{\theta (\theta+1)}2-2y-A .
\end{equation}
Moreover $s=A+l+y-\binom{\theta}2$. If $\delta\ge l$, then $A\le0$ and $s\ge0$
would give $\binom{\theta}2\le l+y$, contradicting $\theta \ge l+y+2$. Hence
$\delta\le l-1$, $A>0$ and $t\le x-1$. Now $A\delta\ge2A=2\alpha+(\theta-1)(\theta-2)$
and $\alpha+\beta=2\theta-1-2y$, so
\[
M_{\mathrm{NS}}-M_1(a)\ \ge\ \alpha^2-(2\theta-3-2y)\alpha+(\theta-1)(\theta-2).
\]
The discriminant of this quadratic in $\alpha$ is $(2y+3)^2-8-8\theta y<0$, because
$\theta \ge y+4$. Thus $M_{\mathrm{NS}}>M_1(a)$. Next, $\sigma_{\mathrm{NS}}=s(t-s)(t-s+1)\le
s(t-s+1)^2\le4\bigl(\tfrac{t+1}3\bigr)^3\le\tfrac4{27}x^3$ by the AM--GM
inequality. On the other hand $\sigma(a)\ge l(x-l-b')(x-l)^2$ with $b'=y$,
resp.\ $b'=2$, where $x-l\ge x/2$ and $x-l-b'\ge x/3$ (because $x\ge2l+2+b'$
and $b'\le l+1$); so $\sigma(a)\ge lx^3/12\ge x^3/6>\sigma_{\mathrm{NS}}$ for
$l\ge2$. Hence $\Psi_n(QC(r))-\Psi_n(a)=n(M_{\mathrm{NS}}-M_1(a))+\sigma(a)-\sigma
_{\mathrm{NS}}>0$ for every $n\ge1$.
\end{proof}

\begin{lemma}[the competitor $H_{l+1}(r)$]\label{S2h_H}
$H_{l+1}(r)=H(l+1,q,i)$ with $q=x-l-k$; it has $l+1$ parts and top
$x-k+[i>0]\le x-1$. Let $g=(l+1)k-2i$ $(>0)$ and $E(n)=\Psi_n(H_{l+1}(r))
-\Psi_n(a)$. Then
\begin{equation}\label{S2h_EH}
E(n)=c_0+l(k-1)\bigl(Q-ng\bigr),
\end{equation}
where for $B=(y)$
\begin{align*}
c_0&=(l-i)(l+1-i)\bigl(5(l+y-i)+1\bigr),\\
Q&=(l+1)(2l+1)k^2+\bigl(5l^2+3ly+7l+3y+2-3i(2l+1)\bigr)k\\
&\quad+5l^2+5ly+6l+5y+1+8i^2-14il-6iy-10i,
\end{align*}
and for $B=(2,1)$, $Q$ is the same polynomial with $y=3$ and $c_0$ is its value
at $y=3$ minus $12$, by the move in the proof of Lemma \ref{S2h_QC}. In
particular $E$ is non-increasing in $n$.
\end{lemma}

\begin{proof}
$(l+1)q+i=r-\binom{l+1}2=(l+1)(x-l)-(x-l-b)$ gives $q$ and $i$; $q=lk-i+b\ge1$.
Substitute the degrees of $H(l+1,q,i)$ (Section \ref{Sec_Encoding}) and of
$a$ into $nM_1-\sigma$: one gets $M_{l+1}-M_1(a)=-l(k-1)g$, and
$\sigma(a)-\sigma_{l+1}=c_0+l(k-1)Q$ by direct expansion (a polynomial
identity of degree $3$; for $k=1$ it is the small-gap formula).
\end{proof}

\begin{proposition}\label{S2h_Prop}In the situation above, $x\le n-3$ and
$V(n,r,x+1)>V(n,r,x)$.
\end{proposition}

\begin{proof}
Write $n_U=N/\lambda$ with
$\lambda=2(x-2l)$, $4(x-2l-1)$, $2(x-4)$ in the three cases of Lemma
\ref{S2h_Moves}, and put $D=\lambda Q-gN$. By (\ref{S2h_EH}),
\[
E(n_U)=c_0+\frac{l(k-1)}{\lambda}\,D .
\]
We show $E(n_U)>0$ unless $l\ge2$, $k=2$ and $\delta\ge2$:
\begin{itemize}
\item if $l\ge2$ and $k\ge3$: $D>0$ (and $D>12\lambda/(l(k-1))$ when $c_0<0$), by
Appendix \ref{S2h_App};
\item if $l\ge2$, $k=2$ and $\delta\le1$: the condition $\delta\le1$ means
$\binom{x-l+2}2>r$, and under this condition $D>0$ (with the same margin),
Appendix \ref{S2h_App};
\item the triangle tail with $l=1$ has $k\ge2$ and is settled in Appendix
\ref{S2h_App} directly.
\end{itemize}
If $l\ge2$, $k=2$ and $\delta\ge2$, Lemma \ref{S2h_QC} shows that $QC(r)$, which has top
$\le x$, beats $a$ for every $n$; this contradicts the capped optimality of
$a$. Otherwise $E(n_U)>0$, and since $E$ is non-increasing,
$\Psi_n(H_{l+1}(r))>\Psi_n(a)$ for all $n\le n_U$; as $H_{l+1}(r)$ has top
$\le x$, capped optimality forces $n>n_U>x+2$. Hence $x\le n-3$, and by
Lemma \ref{S2h_Moves} the partition $Ua$, which has top $x+1\le n-2$,
satisfies $\Psi_n(Ua)>\Psi_n(a)$. Thus $V(n,r,x+1)>V(n,r,x)$ in all cases.

\end{proof}

\begin{remark}
The competitor $H_{l+1}(r)$ alone does not suffice: for $k=2$, small $y$ and $l\ge9$ it can
lose at $n_U$ (for instance $a=(56,55,\dots,37,1)$); in that case
Lemma \ref{S2h_QC} applies.
\end{remark}

\subsection{The induction}

\begin{theorem}
\label{Tm_Induction}For all $n\ge3$, $r\ge0$ and $1\le m\le n-2$, every 
optimal solution of $P(n,r,m)$ is a family partition or of the form 
$(m,m-1,\dots,m-l+1,B)$ with $B\in\{(y),(2,1)\}$ and a gap $\ge4$ above $B$. 
Consequently every maximizer of $\Psi_n$ with $a_1\le n-2$ is a family 
partition.
\end{theorem}
\begin{proof}
Induction on the number $k$ of parts of an optimal solution 
$a=(x,a^{\prime})$; for $k\le1$, $a$ is in the family. Let $k\ge2$. By Lemma 
\ref{Lemma_Tail}, $a^{\prime}$ is optimal for $P(n-1,r-x,x-1)$, and 
$x-1\le(n-1)-2$, so the induction hypothesis applies to $a^{\prime}$.

\emph{(i) $a^{\prime}=(x-1,\dots,x-l^{\prime},B)$ with $B\in\{(y),(2,1)\}$ and
 gap $\ge4$.} Then $a$ has the same shape with $l=l^{\prime}+1$, and is light 
by Lemma \ref{Lemma_Exch}(3). If $x<m$, then $a$ is optimal for $P(n,r,x)$ (a 
partition with top $\le x$ better than $a$ would be feasible for cap $m$), 
$x\le n-3$, and Theorem \ref{Tm_S2star} gives $V(n,r,x+1)>V(n,r,x)=\Psi_n(a)$ 
with $x+1\le m$, a contradiction. So $x=m$.

\emph{(ii) $a^{\prime}=F$ is a family partition.} Let $\gamma=x-f_1$. If 
$\gamma=1$, $a$ is in the family. If $\gamma=2$, then either $a$ is in the 
family or it has two $2$-gaps with only $1$-gaps between them, excluded by 
Lemma \ref{Lemma_Exch}(2) (there is no gap $\ge4$ in between). $\gamma=3$ is 
excluded by Lemma \ref{Lemma_Exch}(1). Let $\gamma\ge4$. If 
$F\in\{(y),(2,1)\}$, then $a$ has the shape with $l=1$ and $x=m$ as in (i). 
Otherwise $F=H(h,q,i)$ with $h\ge2$, $F\not =(2,1)$; the partition $g(f,x-1)$ 
is feasible for $P(n-1,f,x-1)$ and $F$ is optimal there, so 
$\Psi_{n-1}(F)\ge\Psi_{n-1}(g)$, and $n\ge x+2$. Theorem \ref{Tm_K} with 
$(N,z)=(n,x)$ gives $\Psi_n(H_{h+1}(r))>\Psi_n(a)$; by Lemma 
\ref{Lemma_Mintop} the top of $H_{h+1}(r)$ is $\le x\le m$, so it is feasible 
for $P(n,r,m)$, contradicting optimality of $a$.

For the last statement take $m=n-2$: the shape $(n-2,\dots,B)$ with 
$B\in\{(y),(2,1)\}$ is light and optimal for $P(n,r,n-2)$, which contradicts 
$x\le n-3$ in Theorem \ref{Tm_S2star}.
\end{proof}

\section{Proof of the selection rule}\label{App_Selection}\label{Pr_Selection}

We prove Theorem \ref{Tm_Selection}; throughout, $r\ge4$ and only members
feasible at the given order are compared.

\subsection{Part (a): the star}

Recall that $y_h=\dfrac{\sigma_1-\sigma_h}{M_1-M_h}$ for $2\le h\le t-1$. By Lemma 
\ref{Lemma_Shape}, $L_1(n)\ge L_h(n)$ iff $n\ge y_h$, with equality iff 
$n=y_h$.

\begin{proposition}
\label{Prop_Y2}For $r\ge4$: $y_2=\frac32r+\frac{11}2+\frac{12}{r-3}$ ($r$ 
odd), $y_2=\frac32r+\frac{11}2+\frac7{r-2}$ ($r$ even). In particular 
$y_2>r+2$.
\end{proposition}
\begin{proof}
$H_2$ is the book $K_2\vee\overline{K_s}$ for $r=2s+1$ (degrees $s+1$ twice and $2$ $s$ times;
 $p=s(s-1)$, $\sigma=2s(s-1)^2$) and the book with one pendant edge at a spine
 vertex for $r=2s+2$ (degrees $s+2$, $s+1$, $2$ ($s$ times) and $1$; $p=s^2$, 
$\sigma=2s^3-s^2+3s+2$). Then 
$y_2=\frac{(2s+1)4s^2-2s(s-1)^2}{2s(s-1)}=3s+7+\frac6{s-1}$, resp.\ 
$y_2=\frac{(2s+2)(2s+1)^2-(2s^3-s^2+3s+2)}{2s^2}=3s+\frac{17}2+\frac7{2s}$.
\end{proof}

\begin{theorem}
\label{Tm_YC}If $r\ge30$ and $3\le h\le t-1$ then $y_h<\frac{3r+11}2<y_2$.
\end{theorem}

\begin{proof}
Let $N=\frac{3r+11}2$ and 
$G(h,q,i)=2(L_1(N)-L_h(N))=(3r+11)(M_1-M_h)+2\sigma_h-2r(r-1)^2$ with 
$r=\binom h2+hq+i$. As $L_1-L_h$ is strictly increasing in $n$, $G>0$ gives 
$y_h<N$, and $N<y_2$ by Proposition \ref{Prop_Y2}.
Fix $h$ and $r$; then $\rho=r-\binom h2=hq+i$ is fixed, and we put
$\tilde q=\rho/h=q+i/h$. By (\ref{For_Rho}), $M_h$ and $\sigma_h$ are the
values of their formulas at $(h,\tilde q,0)$, plus $-i(h-1)(h-i)/h$ and
$i(h-i)\bigl[h^2(h-i)+h^2+2h(\rho-i)+3\rho-h-2i\bigr]/h^2$, respectively.
As $0\le i<h\le\rho$ (recall $q\ge1$ for $h\le t-1$), both corrections
increase $G$, so $G(h,q,i)\ge G(h,\tilde q,0)=\frac18h(h-1)P_0(h,\tilde q)$
with
\begin{align*}%
P_0&=h^4+6h^3q-14h^3+12h^2q^2-66h^2q+61h^2\\%
&\quad+8hq^3-84hq^2+192hq-136h-16q^3+120q^2-264q+124.%
\end{align*}
Substituting $h=h_0+a$, $q=q_0+b$ gives polynomials in $a,b$ with
non-negative coefficients and positive constant term for
$(h_0,q_0)=(3,6),(5,4),(6,\frac52),(7,2),(8,1)$; for example,
\begin{align*}%
P_0(8+a,1+b)&=a^4+6a^3b+24a^3+12a^2b^2+102a^2b+199a^2\\%
&\quad+8ab^3+132ab^2+528ab+604a\\%
&\quad+48b^3+360b^2+696b+252.%
\end{align*}
Now $\tilde q\ge q\ge1$, and $r\ge30$ gives $\rho\ge30-\binom h2$, so
$\tilde q\ge9,6,4,\frac52$ for $h=3,4,5,6$. Hence $P_0(h,\tilde q)>0$ and
$G>0$, except possibly when $h=7$ and $q=1$. There $r=28+i$ forces
$2\le i\le6$, and $G(7,1,i)=12(76i-6i^2-77)>0$.
\end{proof}

For $4\le r\le29$ the numbers $y_h$ are explicit rationals; Table 
\ref{Tab_Small} lists $y_2$, $y_{t-1}$ ($\mathrm{NS}$) and the largest $y_h$ with $3\le %
h\le t-2$.

\begin{table}[ht]\centering\scriptsize
\caption{$y_2$, $y_{t-1}$ and $\max_{3\le h\le t-2}y_h$ for $4\le r\le29$; the
 last column gives the overall maximizing $h$ among $2\le h\le %
t-1$.}\label{Tab_Small}
\begin{tabular}{rrrrrl}\hline
$r$&$t$&$y_2$&$y_{t-1}$&$\max_{3\le h\le t-2}y_h$&overall argmax\\\hline
4&3&15&15&--&2 (=$\mathrm{NS}$)\\5&3&19&19&--&2 
(=$\mathrm{NS}$)\\6&4&65/4&25&--&3\\7&4&19&20&--&3\\8&4&56/3&190/9&--&3\\9&4&21&95/4&--&3\\
10&5&171/8&27&390/17&4\\11&5&47/2&180/7&531/22&4\\12&5&121/5&238/9&236/9&4\\13&5&131/5&309/11&897/34&4\\14&5&325/12&393/13&1133/41&4\\
15&6&29&98/3&483/16&5\\16&6&30&357/11&1772/57&5\\17&6&223/7&2156/65&358/11&5\\18&6&527/16&861/25&859/25&5\\19&6&139/4&3066/85&1009/29&5\\20&6&323/9&721/19&3544/99&5\\
21&7&113/3&40&4172/109&6\\22&7&777/20&161/4&1604/41&6\\23&7&203/5&5536/135&5525/137&6\\24&7&460/11&1053/25&6311/151&6\\25&7&479/11&2392/55&478/11&\textbf{2}\\26&7&1075/24&811/18&2687/61&6\\27&7&93/2&608/13&3014/67&6\\
28&8&621/13&243/5&2034/43&7\\29&8&643/13&540/11&11316/235&\textbf{2}\\\hline
\end{tabular}\end{table}

\begin{corollary}
\label{Cor_Argmax}$\arg\max_{2\le h\le t-1}y_h$ is a single member: $h=2$ iff 
$r\in\{4,5,25\}$ or $r\ge29$, and $h=t-1$ ($\mathrm{NS}$) for $6\le r\le28$, $r\ne25$. 
Hence $n^{\ast}(r)=\max_{2\le h\le t-1}y_h$ equals $y_2$ for $r\ge29$.
\end{corollary}
\begin{proof}
For $4\le r\le29$ this is read off from Table \ref{Tab_Small} (for $r=4,5$ we
have $t-1=2$). For $r\ge30$, Proposition \ref{Prop_Y2} and Theorem \ref{Tm_YC}
give $y_h<\frac{3r+11}2<y_2$ for $3\le h\le t-1$.
\end{proof}

Let $h^{\dagger}$ denote the unique index maximizing $y_h$ in Corollary \ref{Cor_Argmax}.

\begin{theorem}
\label{Tm_Starfam}Within $\mathcal F_r$: $K_n-E(K_{1,r})$ is a maximizer iff
$n\ge n^{\ast}(r)$, and the unique one iff $n>n^{\ast}(r)$. For $r\ge29$ this
is $n\ge\lceil3(r+4)/2\rceil$, and no tie involves $K_n-E(K_{1,r})$ (ties
between other classes can occur, e.g.\ classes $2$ and $3$ at $(n,r)=(134,149)$).
\end{theorem}
\begin{proof}
If the star is feasible ($n\ge r+2$) all members are (Lemma 
\ref{Lemma_Shape}). For $n\ge n^{\ast}(r)>r+2$ we have $L_1(n)\ge L_h(n)$ for 
all $h$, with equality only at $n=y_h=n^{\ast}(r)$. If 
$n<n^{\ast}(r)=y_{h^\dagger}$, either the star is infeasible or 
$L_{h^\dagger}(n)>L_1(n)$. For odd $r\ge29$, $0<12/(r-3)<1$ and 
$\frac{3r+11}2\in\mathbb Z$; for even $r\ge30$, $0<7/(r-2)<\frac12$; in both 
cases $\lceil n^{\ast}\rceil=\lceil3(r+4)/2\rceil$ and $n^{\ast}\not \in %
\mathbb Z$.
\end{proof}

\subsection{Part (b): the range of \texorpdfstring{$\mathrm{NS}$}{NS}}

For $h\le t-2$ let $\Delta_h(n)=L_h(n)-L_{\mathrm{NS}}(n)=n(M_h-M_{\mathrm{NS}})-(\sigma_h-\sigma_{\mathrm{NS}})$.

\begin{lemma}
\label{Lemma_Upperhalf}Let $t\ge4$, $t/2\le h\le t-2$, $n=v_h+1$. Then
$\Delta_h(n)<0$.
\end{lemma}

\begin{proof}
Put $d=t-h\in[2,h]$ and let $a_1=v_h-1$, so $n=a_1+2$.
\emph{Bounds on $q$.} From $r\ge\binom t2$: $hq+i\ge hd+\binom d2\ge hd$, and 
$i\le h-1$, so $q\ge d$. From $r<\binom{t+1}2$: $hq\le %
h(d+1)+\binom{d+1}2-1<\frac32h(d+1)$, so $2q\le3d+2$. Hence $a_1\ge q+h-1\ge %
t-1$ and $n\le q+h+2$.
\emph{Symmetric differences.} Let $R=D_h\setminus D_{t-1}$, 
$A=D_{t-1}\setminus D_h$; $\left\vert A\right\vert =\left\vert R\right\vert %
\ge1$. Since $q+h-1\ge t-1$, $D_h$ contains all cells with $j\le h$, $\ell\le %
t-1$, so each cell of $R$ has $j\le h$ and $t\le\ell\le a_1$. Each cell of $A$
 has $h+1\le j\le\ell\le t$: the cells of $D_{t-1}$ of level $\le t-1$ missing
 from $D_h$ have $j>h$, and $(j,t)\in D_h$ for $j\le\min(s,h)$ (clear if 
$q+h-1\ge t$; otherwise $q=d$, level $t$ is the top level of $D_h$ with 
$i=s+\binom d2>s$ cells).
\emph{Weights.} By (\ref{For_CellsDiff}), 
$w_n(j+1,\ell)-w_n(j,\ell)\ge2n-2\ell+4>0$ for $j+1\le\ell\le n-1$ (all 
relevant levels are $\le\max(t,a_1)\le n-1$); so cells of $R$ weigh at most 
$w_n(h,\ell)$ and cells of $A$ at least $w_n(h+1,\ell)$. For $\ell\ge t$: 
$w_n(h,\ell+1)-w_n(h,\ell)\le2(q-3d)<0$ since $q<\frac32(d+1)\le3d$; so every 
cell of $R$ weighs at most $w_n(h,t)$. Row $h+1$ is a concave quadratic in 
$\ell$, hence on $[h+1,t]$ at least $\min\{w_n(h+1,h+1),w_n(h+1,t)\}$; here 
$w_n(h+1,t)-w_n(h,t)=2n+4t-6h-2>0$ and 
$w_n(h+1,h+1)-w_n(h,t)=(d-2)(2h-2n)+3d^2+d-2\ge d+10>0$ because 
$2n\le2h+3d+6$. So every cell of $A$ outweighs every cell of $R$ and $L_{\mathrm{NS}}(n)-L_h(n)=\sum_Aw_n-\sum_Rw_n>0$.
\end{proof}

\begin{lemma}
\label{Lemma_Mhalf}Let $t\ge4$, $t/2\le h\le t-2$. Then $M_h\le M_{\mathrm{NS}}$.
\end{lemma}

\begin{proof}
Put $d=t-h$, $D=d(d-1)$, $e=\binom d2+s$, $k=q-d$. Then $\rho=r-\binom h2=hd+e$ and 
$e=kh+i$, $k=\left\lfloor e/h\right\rfloor$. Inserting into (\ref{For_Rho}) 
and into $M_{\mathrm{NS}}$ gives the exact identity
\[%
4(M_{\mathrm{NS}}-M_h)=4(h-e)D+D(d+1)(d-2)+4k(h-1)\bigl(2e-(k+1)h\bigr)=:F(e).%
\]
$F$ is continuous and piecewise affine in $e$, so $F\ge\min_kF(kh)$ with 
$F(kh)=D(d+1)(d-2)+4\eta(k)$, $\eta(k)=h(k-1)(k(h-1)-D)$.
If $D\le h-1$: $\eta(0)=hD\ge0$, $\eta(1)=0$, $\eta(k)\ge0$ for $k\ge2$, so 
$F\ge0$.
If $D>h-1$: $\min_{k\in\mathbb R}\eta(k)=-\frac{h(D-h+1)^2}{4(h-1)}$, which 
increases in $h$ on $d\le h<D+1$, hence is $\ge-\frac14d(d-1)^3$ for $h\ge d$;
 so $F\ge d(d-1)(d+1)(d-2)-d(d-1)^3=d(d-1)(d-3)$, which is $\ge0$ for $d\ge3$,
 and for $d=2$ gives $4(M_{\mathrm{NS}}-M_h)\ge-2$, so $M_{\mathrm{NS}}-M_h\ge0$ by 
integrality.
\end{proof}

\begin{lemma}
\label{Lemma_Lowerhalf}If $1\le h<t/2$ then $\sigma_h>\sigma_{\mathrm{NS}}$.
\end{lemma}
\begin{proof}
By AM--GM, $\sigma_{\mathrm{NS}}\le s(t+1-s)^2\le\frac4{27}(t+1)^3$. If
$t\le4$, then $h=1$ and $\sigma_1=r(r-1)^2\ge36>\frac4{27}\cdot125$. Let
$t\ge5$. As $i\le h-1$ and $h\le\frac{t-1}2$,
$hq\ge r-\binom{h+1}2+1>\binom t2-\binom{h+1}2$; the right-hand side and its
quotient by $h$ decrease in $h$, so $hq\ge\frac18(t-1)(3t-1)$ and
$q\ge\frac14(3t-1)$. Since $iq^3\ge iq(q-1)^2$,
\[%
\sigma_h\ge hq(q-1)^2\ge\tfrac1{128}(t-1)(3t-1)(3t-5)^2>\tfrac4{27}(t+1)^3,%
\]
because $27(t-1)(3t-1)(3t-5)^2-512(t+1)^3=729u^4+10666u^3+54612u^2+105624u+40608$
at $t=5+u$.
\end{proof}

\begin{theorem}[range of $\mathrm{NS}$]
\label{Tm_RangeNS}Let $C^+=\{h\le t-2:M_h>M_{\mathrm{NS}}\}$ ($1\in C^+$) and
$n_{\mathrm{NS}}(r)=\min_{h\in C^+}\max\bigl(v_h,\left\lfloor(\sigma_h-\sigma_{\mathrm{NS}})/(M_h-M_{\mathrm{NS}})\right\rfloor\bigr)$.
For $n\ge v_{\mathrm{NS}}+1$, $\mathrm{NS}$ is a maximizer within $\mathcal F_r$ iff $n\le %
n_{\mathrm{NS}}(r)$. Moreover $C^+\subseteq\{h<t/2\}$, and a member $h\le t-2$ with
$h\notin C^+$ is never optimal.
\end{theorem}
\begin{proof}
$\mathrm{NS}$ is feasible whenever any member is, so $\mathrm{NS}$ is a maximizer iff $\Delta_h(n)\le0$
for all $h\le t-2$ with $v_h\le n-1$.
Let $h\not\in C^+$, so that $\Delta_h(n)$ is non-increasing in $n$. If
$h\ge t/2$, then $\Delta_h$ is negative at the least feasible order $n=v_h+1$
(Lemma \ref{Lemma_Upperhalf}), hence wherever $H_h$ is feasible;
if $h<t/2$, $\Delta_h(n)\le-(\sigma_h-\sigma_{\mathrm{NS}})<0$ by Lemma 
\ref{Lemma_Lowerhalf}. This proves the last claim, and $C^+\subseteq\{h<t/2\}$
 by Lemma \ref{Lemma_Mhalf}.
For $h\in C^+$, $\Delta_h(n)>0$ iff $n>x_h:=(\sigma_h-\sigma_{\mathrm{NS}})/(M_h-M_{\mathrm{NS}})$; so $h$ beats $\mathrm{NS}$ at integer $n$ iff $n>\max(v_h,\left\lfloor %
x_h\right\rfloor)$.
\end{proof}

\subsection{Part (c): the order of the winners}

\begin{lemma}
\label{Lemma_Env}If $h<h^{\prime}$, $h$ is optimal at $n$ and $h^{\prime}$ is 
optimal at $n^{\prime}>n$, then $M_{h^{\prime}}\ge M_h$.
\end{lemma}
\begin{proof}
By Lemma \ref{Lemma_Shape}, $h^{\prime}$ is feasible at $n$ and $h$ at 
$n^{\prime}$. Subtract $L_h(n)\ge L_{h^{\prime}}(n)$ from 
$L_{h^{\prime}}(n^{\prime})\ge L_h(n^{\prime})$: 
$(n^{\prime}-n)(M_{h^{\prime}}-M_h)\ge0$.
\end{proof}

\begin{lemma}
\label{Lemma_Mdec}If $r\ge2h(h+1)$ then $M_h>M_{h+1}$. Hence 
$M_1>\dots>M_{h_B}$, $h_B=\lceil t/2\rceil-1$.
\end{lemma}
\begin{proof}
Let $m(h)=\rho^2/h+(3h-2)\rho+h(h-1)^2$. Since $0\le i(h-1)(h-i)/h\le %
h(h-1)/4$, (\ref{For_Rho}) gives $m(h)-\frac{h(h-1)}4\le M_h\le m(h)$, so it 
suffices that $m(h)-m(h+1)>\frac{h(h-1)}4$, which is equivalent to 
$E(r)=4r^2-8(h^2+h)r+2h^4+6h^3+4h^2>0$. $E$ increases for $r\ge h^2+h$ and 
$E(2h^2+2h)=2h^4+6h^3+4h^2>0$. For $h\le h_B-1$ we have $h+1<t/2$, so 
$2h(h+1)<\binom t2\le r$.
\end{proof}

\begin{theorem}[order of the winners]
\label{Tm_Order}Let $h_1=\max C^+$. An optimal member has index in 
$\{1,\dots,h_1\}\cup\{t-1\}$. Moreover, 
$M_1>\dots>M_{h_1}>M_{\mathrm{NS}}$. If $h$ is optimal at $n$ and $h^{\prime}$ at 
$n^{\prime}>n$ then $h^{\prime}\le h$ ($\mathrm{NS}$ counted as the largest); each member
 is optimal on an interval. The winners are $\mathrm{NS}$ up to $n_{\mathrm{NS}}(r)$, then a 
subsequence of $h_1,\dots,2$ in decreasing order, then the star from
$n^{\ast}(r)$ on. If $h+1$ and $h$ are consecutive winners, the switch occurs
at the least integer $n\ge\max(z_h,v_h+1)$, with
$z_h=\frac{\sigma_h-\sigma_{h+1}}{M_h-M_{h+1}}=\frac{2h+1}{h(h+1)}r+O_h(1)$
as $r\to\infty$; since $v_h=r/h+O(h)$, for fixed $h$ and large $r$ this is
$\lceil z_h\rceil$.
\end{theorem}
\begin{proof}
By Theorem \ref{Tm_RangeNS} and Lemma \ref{Lemma_Mdec}, $C^+$ is an initial 
segment $\{1,\dots,h_1\}$ of $\{1,\dots,h_B\}$ on which $M$ is strictly 
decreasing. If $h^{\prime}>h$ were optimal later, then $M_{h^{\prime}}<M_h$ 
contradicts Lemma \ref{Lemma_Env}. Applying this to $(n_1,n)$ and $(n,n_2)$ 
gives the interval property. $\mathrm{NS}$ comes first by Theorem \ref{Tm_RangeNS}, the 
star last by Theorem \ref{Tm_Starfam}. If $h+1$ and $h$ are consecutive
winners, then $h+1$ is optimal until $h$ is feasible and $L_h(n)\ge L_{h+1}(n)$,
that is, $n\ge v_h+1$ and $n\ge z_h$ (as $M_h>M_{h+1}$); from then on $h$ is
optimal.
For the asymptotics, (\ref{For_Rho}) gives $M_h=\frac{r^2}h+O_h(r)$ and 
$\sigma_h=\frac{r^3}{h^2}+O_h(r^2)$, so 
$z_h=\frac{r^3(h^{-2}-(h+1)^{-2})+O_h(r^2)}{r^2(h^{-1}-(h+1)^{-1})+O_h(r)}$.
\end{proof}

The numerical values in Theorem \ref{Tm_Selection} were computed from these
formulas; for $r\le1000$ we also compared all members directly for every $n$.

\section{A sufficient star range with a short proof}\label{Sec_Starthm}

We give a short self-contained proof that $K_n-E(K_{1,r})$ is the unique maximizer
when $r\ge7$ and $n\ge3r$; the exact range is given in
Theorem \ref{Tm_Selection}(a).

\begin{lemma}
\label{Lemma_Star}For the star $K_{1,r}$ we have $M_1(K_{1,r})=r(r+1)$ and 
$\sigma(K_{1,r})=r(r-1)^2$. Hence for $n\ge r+2$,
\[%
\sigma\bigl(K_n-E(K_{1,r})\bigr)=r(r+1)(n-1-r).%
\]

\end{lemma}

\begin{proof}
By Lemma \ref{Lemma_Complement}, $\sigma=n %
r(r+1)-4r^2-r(r-1)^2=r\bigl[n(r+1)-(r+1)^2\bigr]$.
\end{proof}

\begin{corollary}
\label{Cor_Psi}Let $G$ be a graph with $n$ vertices and $\binom n2-r$ edges, 
and $H=\overline G$. Then
\[%
\sigma(G)=r\bigl((r+1)n-4r\bigr)-\mathcal C_n(H),\qquad %
\mathcal C_n(H)=2n\,p(H)+\sigma(H).%
\]

\end{corollary}
\begin{proof}
This follows from Lemma \ref{Lemma_Complement} and Lemma \ref{Lemma_M1p}.
\end{proof}
\noindent Thus maximizing $\sigma(G)$ amounts to minimizing $\mathcal C_n(H)$; in the
notation of Section \ref{App_HypL}, $\Psi_n=nr(r+1)-2r^2-\mathcal C_n$.

In the following lemma $H$ has $r$ edges, $u$ is a vertex of maximum degree
$\Delta$ of $H$, and $\tau=r-\Delta$ is the number of edges not incident with
$u$; $\tau=0$ iff $H$ is a star up to isolated vertices.

\begin{lemma}
\label{Lemma_Four}\begin{enumerate}

\item[(a)] $p(H)\ge \tau(\Delta-2)$; moreover, if $\tau\ge\max\{\Delta,4\}$, then
$p(H)\ge \tau(\Delta-2)+1$.

\item[(b)] $p(H)\ge\frac12 r(r+1-2\Delta)$.

\item[(c)] $\sigma(H)\ge\Delta(\Delta-1)^2-4\tau(\Delta-1)$.

\item[(d)] If $r<\binom{\Delta+1}2$, then $\sigma(H)>0$.
\end{enumerate}
\end{lemma}
\begin{proof}
(a) An edge $e=xy$ with $u\not \in \{x,y\}$ is disjoint from $uz$ for each of
the $\Delta-\left\vert \{x,y\}\cap N(u)\right\vert \ge\Delta-2$ vertices
$z\in N(u)\setminus\{x,y\}$. These pairs are distinct for distinct $e$, and
distinct from the $p(H-u)$ disjoint pairs avoiding $u$. Hence
$p(H)\ge\sum_{e\in E(H-u)}(\Delta-\left\vert e\cap N(u)\right\vert )+p(H-u)\ge
 \tau(\Delta-2)$.
If $p(H)=\tau(\Delta-2)$, then every edge of $H-u$ has both ends in $N(u)$ and
the $\tau$ edges of $H-u$ pairwise intersect. If $\tau\ge4$, these edges form a
star: otherwise three of them form a triangle, and a fourth edge meeting all
three sides of the triangle would contain two of its vertices, so it would be
a side itself. This star has $\tau+1$ vertices in $N(u)$, which implies
$\tau+1\le\Delta$, a contradiction when $\tau\ge\Delta$.
(b) By Lemma \ref{Lemma_M1p}, $2p(H)=r(r+1)-M_1(H)$, and 
$M_1(H)\le\Delta\sum_v d_H(v)=2r\Delta$.
(c) For $z\in N(u)$ let $a_z=d_H(z)-1$; then $\sum_{z\in N(u)}a_z\le2\tau$, since
each edge of $H-u$ is counted at most twice. Using only the edges at $u$ and
$(x-a)^2\ge x^2-2xa$, $\sigma(H)\ge\sum_{z\in
N(u)}(\Delta-1-a_z)^2\ge\Delta(\Delta-1)^2-4\tau(\Delta-1)$.
(d) If $\sigma(H)=0$, every component of $H$ is regular; the component of $u$
is then $\Delta$-regular and has at
least $\binom{\Delta+1}2$ edges, which is more than $r$.
\end{proof}

\begin{theorem}
\label{Tm_Star}Let $r\ge7$ and $n\ge3r$. Among all graphs with $n$ vertices 
and $\binom n2-r$ edges, $K_n-E(K_{1,r})$ is the
unique graph with maximum $\sigma$, and 
$\sigma(K_n-E(K_{1,r}))=r(r+1)(n-1-r)$.
\end{theorem}
\begin{proof}
By Corollary \ref{Cor_Psi} and Lemma \ref{Lemma_Star}, it suffices to show
$\mathcal C_n(H)>r(r-1)^2=\mathcal C_n(K_{1,r})$ for every graph $H$ with
 $r$ edges that is not $K_{1,r}$ plus isolated vertices. Since $p(H)\ge0$ and
$n\ge3r$, we have $\mathcal C_n(H)\ge 6r\,p(H)+\sigma(H)$, so it is enough to prove
\[%
D(H):=6r\,p(H)+\sigma(H)-r(r-1)^2>0 .%
\]
Such an $H$ has $\tau\ge1$. We distinguish three cases.

\emph{Case 1: $\Delta\ge\frac r2+2$.} Since $x(x-1)^2$ increases by $x(3x-1)\le(r-1)(3r-4)$ from $x$ to $x+1$ for
$x\le r-1$, we have $r(r-1)^2-\Delta(\Delta-1)^2\le \tau(r-1)(3r-4)$. Lemma
\ref{Lemma_Four}(a),(c) give
$D(H)\ge
\tau\bigl[6r(\Delta-2)-4(\Delta-1)-(r-1)(3r-4)\bigr]=\tau\bigl[(6r-4)\Delta-3r^2-5r\bigr]$,
 and
$(6r-4)\Delta\ge(6r-4)(\frac r2+2)=3r^2+10r-8>3r^2+5r$.

\emph{Case 2: $\Delta\le\frac r3+\frac12$.} Lemma \ref{Lemma_Four}(b) gives $p(H)\ge\frac{r^2}6$, which implies
$D(H)\ge r^3-r(r-1)^2>0$.

\emph{Case 3: $\frac r3+\frac12<\Delta<\frac r2+2$.} By Lemma \ref{Lemma_Four}(a),(b),
\begin{align*}%
D(H)&\ge r\bigl[6(r-\Delta)(\Delta-2)-(r-1)^2\bigr]+\sigma(H),\\%
D(H)&\ge r\bigl[3r(r+1-2\Delta)-(r-1)^2\bigr]+\sigma(H).%
\end{align*}
If $r\ge15$, concavity of $g(x)=(r-x)(x-2)$ gives 
$g(\Delta)\ge\min\{\frac{r(r-4)}4,\frac{(4r-3)(2r-9)}{36}\}$, and
$6g(\Delta)>(r-1)^2$ follows from $r^2-8r-2>0$ and $2r^2-30r+21>0$, both valid
 for $r\ge15$.
If $7\le r\le14$, a direct evaluation of the two brackets for the integers 
$\Delta$ of Case~3
(Table \ref{Tab_Case3}) shows that one of them is positive, except for 
$(r,\Delta)\in\{(7,4),(7,5),(8,4),(9,4)\}$.
For $r=7$ and $\Delta\in\{4,5\}$ the first bracket is $0$, and $\sigma(H)>0$ 
by Lemma \ref{Lemma_Four}(d), since
$7<\binom{\Delta+1}{2}$. For $(r,\Delta)=(8,4)$ and $(9,4)$ we have
$\tau\ge\max\{\Delta,4\}$, so
Lemma \ref{Lemma_Four}(a) gives $p(H)\ge9$ and $p(H)\ge11$, respectively, 
which implies
$D(H)\ge 48\cdot9-392>0$ and $D(H)\ge54\cdot11-576>0$.
\end{proof}

\begin{table}[ht]\centering
\caption{Case 3 of Theorem \ref{Tm_Star}: $A=6(r-\Delta)(\Delta-2)$, 
$B=3r(r+1-2\Delta)$, $T=(r-1)^2$.}\label{Tab_Case3}
\begin{tabular}{c|c|l}
$r$ & $T$ & $\Delta:(A,B)$\\\hline
7 & 36 & $3:(24,42)$, $4:(36,0)$, $5:(36,-42)$\\
8 & 49 & $4:(48,24)$, $5:(54,-24)$\\
9 & 64 & $4:(60,54)$, $5:(72,0)$, $6:(72,-54)$\\
10 & 81 & $4:(72,90)$, $5:(90,30)$, $6:(96,-30)$\\
11 & 100 & $5:(108,66)$, $6:(120,0)$, $7:(120,-66)$\\
12 & 121 & $5:(126,108)$, $6:(144,36)$, $7:(150,-36)$\\
13 & 144 & $5:(144,156)$, $6:(168,78)$, $7:(180,0)$, $8:(180,-78)$\\
14 & 169 & $6:(192,126)$, $7:(210,42)$, $8:(216,-42)$
\end{tabular}
\end{table}

\begin{corollary}
\label{Cor_StarCyclic}Let $r\ge7$, $n\ge3r$ and $c=\binom{n-1}2-r$. Then 
$\sigma_{\max}(n,c)=r(r+1)(n-1-r)$, and
$K_n-E(K_{1,r})$ is the unique connected $c$-cyclic graph with $n$ vertices 
attaining it.
\end{corollary}
\begin{proof}
Since $n\ge r+2$, the star $K_{1,r}$ leaves a vertex of $K_n$ uncovered; this 
vertex is universal in
$K_n-E(K_{1,r})$, which is therefore connected. The claim follows from Theorem
 \ref{Tm_Star}.
\end{proof}

\begin{remark}
The bound $n\ge3r$ is sharp for $r=7$: for $H_7=K_4$ with a pendant edge, 
$p(H_7)=6$ and $\sigma(H_7)=12$, so
$\mathcal C_{20}(H_7)=252=\mathcal C_{20}(K_{1,7})$ and $K_{20}-E(H_7)$, 
$K_{20}-E(K_{1,7})$ both have $\sigma=672$.
\end{remark}

\medskip

\noindent\textbf{Conflicts of interest.}~~The authors declare no conflicts
of interest.

\medskip

\noindent\textbf{Declaration of generative AI use.}~~The authors used Claude Opus (Anthropic) to assist with checking proofs, computer verification of calculations and editing the text. The authors reviewed all content and take full responsibility for the paper.

\medskip

\noindent\textbf{Acknowledgments.}~~This research was partially 
supported by ARIS through projects BI-US-$24$-$26$-$073$ and J1-$70016$ and program P1-$0383$,
 and by the Carolyn Adams Dawson Endowed Professorship fund from the Board of
Regents, Louisiana, USA.

\appendix
\section{Expansions and the certificate for Lemma~K}\label{App_Supp}

This appendix contains the polynomial expansions used in Section
\ref{App_HypL}. Those in Sections A.1--A.3 are identities with explicit
non-negative terms. Section \ref{App_CertK2} contains the computer-verified step of the
paper, Case~2 of Lemma~K with a large gap.

\subsection{Lemma~K: the window value}\label{Lk_AppA}

Substitute $L_0=h+1+\bar q$ with $\bar q\ge0$.

\emph{$P=1$, $K=i+1+n$, $h=i+1+a$ ($0\le n\le a$).} Then
\begin{align*}
V_0+6\sigma^\ast&=5a^3+15a^2i+a^2n+5a^2\bar q+27a^2+10ai^2+4ain+10ai\bar q\\
&\quad+51ai+an^2-4an+15a\bar q+38a+10i^2+4in+10i\bar q\\
&\quad+36i+n^2-5n+10\bar q+16,
\end{align*}
which is positive because $an^2-4an+38a=a(n-2)^2+34a$ and $n^2-5n+16>0$.

\emph{$P\ge2$.}
Write $G_6=V_0+6\sigma^\ast=D^\ast(z+2L_0+6)$. Throughout we use $0\le K\le h$ and
$0\le i\le h-1$.

Since $G_6$ is affine in $L_0$ with coefficient $5A>0$, it suffices to treat
$L_0=h+1$, the smallest admissible value. There, with $p=P-2$, direct expansion gives
$G_6=h(h+1)p^3+g_2p^2+g_1p+g_0$, where
\begin{align*}
g_2&=3Kh+h^3+3h^2+2h-i(h+1),\\
g_1&=K^2h+K(h^2+h-2i)+8h^3+13h^2+5h-i(h^2-5h-6)-i^2(h+1),\\
g_0&=K^2(2h-i)+K(2h^2-10h-i^2+6i)+12h^3-2h^2i+22h^2-7hi^2+9hi+10h\\
&\quad+2i^3-15i^2+i.
\end{align*}
In $g_2$ and $g_1$ the terms with $K$ are non-negative; with $i\le h-1$, dropping
$+5hi$ and $+6i$, one gets $g_2\ge h^3+2h^2+2h+1$ and $g_1\ge6h^3+15h^2+6h-1$.
In $g_0$, use $K^2(2h-i)-10Kh\ge(h+1)K^2-10Kh\ge-25h^2/(h+1)>-25h$ and
$K(2h^2-i^2+6i)\ge0$, and then $i\le h-1$, dropping $+9hi$, $+i$ and $+2i^3$;
this gives $g_0\ge3h^3+23h^2+8h-15>0$. Hence $G_6>0$ for every $P\ge2$.

\subsection{Lemma~K: the star crossover}\label{Lk_AppC}

\begin{align*}
P_0^\ast(2+a,3+b)&=3a^2+2ab^2+22ab+37a+4b^3+48b^2+140b+96,\\
P_0^\ast(3+a,2+b)&=3a^2+2ab^2+18ab+23a+4b^3+38b^2+74b+20,\\
P_0^\ast(5+a,1+b)&=3a^2+2ab^2+14ab+19a+4b^3+30b^2+38b+6,\\
P_1^\ast(2+a,1+b)&=a^3+2a^2b^2+10a^2b+9a^2+4ab^3+32ab^2+60ab+14a\\
&\quad+8b^3+52b^2+52b+8 .
\end{align*}

\subsection{Expansions for the capped two-block lemma}
\label{S2h_App}

We use $\kappa=k-3\ge0$ (for $k\ge3$) and $j=l-i$,
$0\le j\le l$.

\paragraph{Singleton tail, $k\ge3$.} Here $l\ge2$, $1\le y\le l-1$, and
$D=2(x-2l)Q-gN$ with $x=l+y+(l+1)k-i$. Expanding in $\kappa$ and $j$,
\begin{align*}
D&=(l-1)(l+1)^2\kappa^3+4(l^2-1)\kappa^2j
+(5l^3+6l^2y+10l^2+10ly-5l+4y-10)\kappa^2\\
&\quad+(13l+7)\kappa j^2+(6l^2+18ly+9l+12y-15)\kappa j\\
&\quad+(7l^3+29l^2y+22l^2+5ly^2+69ly-5l+5y^2+34y-32)\kappa\\
&\quad+\bigl(10j^3+9lj^2+3l^3-8l^2j\bigr)+(20y+31)j^2
+(34ly-5l+10y^2+58y-9)j\\
&\quad+33l^2y+13l^2+15ly^2+97ly+l+25y^2+68y-33 .
\end{align*}
Every bracket is positive for $l\ge2$, $y\ge1$: in particular
$9lj^2+3l^3\ge2\sqrt{27}\,l^2j>8l^2j$. Hence $D>0$; also $c_0\ge0$.

\paragraph{Triangle tail, $l\ge2$, $k\ge3$.} Here $x=l+3+(l+1)k-i$,
$D=4(x-2l-1)Q-gN$, and
\begin{align*}
D&=2(l-1)(l+1)^2\kappa^3+8(l^2-1)\kappa^2j+(10l^3+44l^2+30l-4)\kappa^2
+(26l+14)\kappa j^2\\
&\quad+(12l^2+90l+18)\kappa j+(14l^3+160l^2+324l+130)\kappa\\
&\quad+\bigl(20j^3+18lj^2+6l^3-16l^2j\bigr)+142j^2+(106l+310)j
+158l^2+568l+500,
\end{align*}
positive since $18lj^2+6l^3\ge2\sqrt{108}\,l^2j>16l^2j$. Here
$c_0=j(j+1)(5j+16)-12=(j+2)(5j^2+11j-6)$ is negative only for $j=0$, where $c_0=-12$; then
$x-2l-1=(l+1)\kappa+l+5$ and
$D\ge(324l+130)\kappa+568l+500>24\bigl((l+1)\kappa+l+5\bigr)$, so
$\frac{l(k-1)}{4(x-2l-1)}D>24>12$ as $l(k-1)\ge4$.

\paragraph{Triangle tail, $l=1$.} Here $a=(x,2,1)$, $x=4+2k-i$,
$i\in\{0,1\}$, $k\ge2$, $H_2(r)$ is the competitor and $\lambda=2(x-4)$.
Writing $\kappa=k-2$: for $i=0$, $c_0=30$ and $D=20(\kappa+2)(\kappa+6)>0$; for
$i=1$, $c_0=-12$, $D=2(10\kappa^2+55\kappa+82)$, $\lambda=2(2\kappa+3)$ and
$\frac{(k-1)D}{\lambda}=\frac{(\kappa+1)(10\kappa^2+55\kappa+82)}{2\kappa+3}
>12$ because $(\kappa+1)(10\kappa^2+55\kappa+82)\ge82+137\kappa>24\kappa+36$.

\paragraph{Singleton tail, $k=2$, $\delta\le1$.} Now $x=2l+2+y+j$. The
condition $\binom{x-l+2}2>r$ reads
$C:=(y+j+2)^2+2l+y+3j+7-2l^2\ge0$ (integers), and
\begin{align*}
D&=10j^3+20j^2y+24j^2+10jy^2+46jy+2j+10l^2(y-j)\\
&\quad+l(-4j^2+16jy-14j+10y^2+38y+2)+20y^2+38y-10 .
\end{align*}
With $e=l-j\ge0$ and $f=y-1\ge0$ one has the identity
\begin{align*}
D&=(4j+l)\,C+\bigl(j^3-3j^2e+4je^2\bigr)+2e^3+j^2+36j^2f+je+34jef+15jf^2\\
&\quad+89jf+23j+8e^2+10e^2f+9ef^2+51ef+33e+20f^2+78f+48 .
\end{align*}
Since $j^3+4je^2\ge4j^2e$, $D\ge48>0$; and $c_0=j(j+1)(5(y+j)+1)\ge0$.

\paragraph{Triangle tail, $l\ge2$, $k=2$, $\delta\le1$.} Now $x=2l+5+j$, the
condition is $C':=(j+7)(j+6)+2l-7-2l^2\ge0$, and
\begin{align*}
D&=20j^3+128j^2+284j+l^2(40-20j)+l(-8j^2+16j+276)+368\\
&=(7j+4l)\,C'+R',
\end{align*}
\[
R'=3j^3+19j^2+18je^2+14je+175j+8e^3+32e^2+136e+368\qquad(e=l-j).
\]
So $D\ge R'\ge368$. If $j=0$, then $c_0=-12$, $x-2l-1=4$, and
$\frac{l(k-1)}{4(x-2l-1)}D=\frac{lD}{16}\ge46>12$.

\medskip
Together with Lemma \ref{S2h_QC} for $k=2$, $\delta\ge2$, this completes the
proof of Theorem \ref{Tm_S2star}.

\subsection{Bernstein certificates}

The inequalities of Section \ref{App_CertK2} have the form $P>0$ on a parameter domain, where $P$ is an
explicit polynomial with rational coefficients. After the substitution of the
parameters by new variables stated below, the domain becomes
$\{(x_1,\dots,x_a)\ge0\}\times[0,1]^b$. Write
$P=\sum_\beta b_\beta(x)\,B_\beta(t)$, where $B_\beta$ are the Bernstein
basis polynomials of $[0,1]^b$ (non-negative on $[0,1]^b$ and summing to $1$).
The \emph{certificate} is the list of the coefficients $b_\beta(x)$,
computed in exact rational arithmetic, together with the check that each
$b_\beta(x)$ has only non-negative monomial coefficients and a positive
constant term. This implies $b_\beta(x)>0$ for $x\ge0$, hence $P>0$ on the
whole domain. If $b=0$, the certificate consists of the
monomial coefficients of $P$. In two places a coefficient contains a block
$c_0+c_1d+c_2d^2$ with $c_1<0$; it is positive because $c_0,c_2>0$ and
$c_1^2<4c_0c_2$, and these blocks are listed below.

\subsection{Lemma~K, Case 2: the certificate}\label{App_CertK2}

We prove $-\gamma>0$, $D_H(z+2)>0$ and
$\alpha\delta-\beta\gamma>0$. With $w=z-k-2-y$ put
\[%
A=h-k-1,\qquad B=h-k,\qquad%
B_0=\frac{3h^2+h}{2}-hk+\frac{k^2+3k}{2}-i>0.%
\]
Eliminating $q$ through $\binom h2+hq+i=f=kz-\binom{k+1}2+y$ and
$z=y+w+k+2$, the large-gap condition $G\ge h+3-e$, i.e., $z\ge q+2h+2$, becomes
exactly $Ay+Bw\ge B_0$, $y,w\ge0$; integrality of $q$ is not used, so the
certificate proves a slightly stronger statement. If $A>0$, this region is covered by
the two pieces
\[%
(y,w)=(B_0/A+Y,W)\quad\text{(piece 1)},\qquad%
(y,w)=((B_0/A)u,(B_0/B)(1-u)+W)\quad\text{(piece 2)},%
\]
with $Y,W\ge0$, $u\in[0,1]$. If $A=0$ (that is, $k=h-1$), we use
$(y,w)=(Y,B_0+W)$ (piece 3). Further $k=1+\kappa$, $h=k+2+d$ in pieces 1
and 2, and $i=0$ ($e=0$) or $i=1+(h-2)\tau$ ($e=1$), with $\kappa,d\ge0$,
$\tau\in[0,1]$; the remainder $i'$ in $R-\binom{h+1}2=(h+1)Q'+i'$,
$0\le i'\le h$, of the competitor $H_{h+1}(R)$ is written as $i'=h\tau'$,
$\tau'\in[0,1]$. After clearing positive factors (powers of $h,h+1,h-k-1,h-k$),
all $18$ certificates have the required signs; the total degree is at most $31$.
\begin{center}
\small
\begin{tabular}{llrrr}
\hline
piece, $e$ & inequalities & coefficients & monomials & min.\ const.\\
\hline
3, 0 & (i); (ii); (iii) & $1;4;4$ & $18;212;520$ & $192$\\
3, 1 & (i); (ii); (iii) & $2;16;24$ & $36;848;3120$ & $144$\\
1, 0 & (i); (ii); (iii) & $1;4;4$ & $203;2224;12744$ & $2538$\\
1, 1 & (i); (ii); (iii) & $3;16;24$ & $609;8896;76464$ & $1782$\\
2, 0 & (i); (ii); (iii) & $3;8;16$ & $507;2808;24240$ & $2160$\\
2, 1 & (i); (ii); (iii) & $9;32;96$ & $1521;11232;145440$ & $1296$\\
\hline
\end{tabular}
\end{center}
Here (i), (ii), (iii) denote $-\gamma>0$, $D_H(z+2)>0$ and
$\alpha\delta-\beta\gamma>0$, and the last column is the smallest constant
term over the three inequalities.
Two coefficients of $-\gamma$ in piece 2 contain the blocks
$d^6\bigl(\tfrac{1081}2-\tfrac{15}2d+162d^2\bigr)$ ($e=0$) and
$\tfrac12d^5\bigl(2853-425d+117d^2\bigr)$ ($e=1$); both quadratics have
negative discriminant. All other monomial coefficients are non-negative.

\subsection{Reproducibility}

The certificate of Section \ref{App_CertK2} is produced by the script
\path{hypLKl_final.py}, with its modules \path{hypLKl_cert.py},
\path{hypLKl_poly.py} and \path{hypLKl_sym.py}, given as ancillary files of
this arXiv submission together with the expected output and a README. It uses
exact rational arithmetic and only the Python standard library, and writes
$c$ for the clique parameter $h$. The polynomials were compared with direct evaluations of $\Psi_n$ for about
$280$ random configurations, and the Bernstein coefficients were recomputed
with SymPy. In addition, Theorem \ref{Tm_K} was checked numerically on about
$5.6\cdot10^6$ instances of Case~2 with $R\le220$; no counterexample was found.

\end{document}